\documentclass[leqno, 10pt, a4paper]{amsart}
\usepackage{amsmath}
\usepackage{amssymb, mathrsfs, mathabx, a4wide}
\usepackage[utf8]{inputenc}
\usepackage[colorlinks=true,citecolor=blue,linkcolor=blue]{hyperref}

\theoremstyle{definition}
\newtheorem{definition}{Definition}[section]
\newtheorem{question}[definition]{Question}

\theoremstyle{plain}
 \newtheorem{theorem}[definition]{Theorem}
 \newtheorem{lemma}[definition]{Lemma}
 \newtheorem{proposition}[definition]{Proposition}
 \newtheorem{corollary}[definition]{Corollary}

\newtheorem{theoremalph}{Theorem}

 \theoremstyle{remark}
 \newtheorem{example}[definition]{Example}
 \newtheorem{remark}[definition]{Remark}
 
   \newtheorem*{claim*}{Claim}

\newcommand{\op}[1]{\operatorname{#1}}
\newcommand{\cf}{\emph{cf}.}

\newcommand{\acoup}[2]{\ensuremath{\left(#1|#2\right)}}

\newcommand{\Tr}{\ensuremath{\op{Tr}}}

\newcommand{\Res}{\ensuremath{\op{Res}}}

\newcommand{\GL}{\op{GL}}

\newcommand{\bB}{\ensuremath{\mathbb{B}}} 
\newcommand{\C}{\ensuremath{\mathbb{C}}} 
\newcommand{\N}{\ensuremath{\mathbb{N}}} 
\newcommand{\R}{\ensuremath{\mathbb{R}}} 
\newcommand{\bS}{\ensuremath{\mathbb{S}}} 
\newcommand{\T}{\ensuremath{\mathbb{T}}} 
\newcommand{\Z}{\ensuremath{\mathbb{Z}}} 

\newcommand{\Rn}{\ensuremath{\R^{n}}}

\newcommand{\cL}{\ensuremath{\mathscr{L}}}
\newcommand{\cS}{\ensuremath{\mathscr{S}}}

\newcommand{\scD}{\mathscr{D}}
\newcommand{\sL}{\mathscr{L}}

\newcommand{\psido}{$\Psi$DO} 
\newcommand{\psidos}{$\Psi$DOs}

\newcommand{\stS}{\mathbb{S}}

\newcommand{\dist}{\op{dist}}

\newcommand{\bt}{\ensuremath{\bullet}}

\newcommand{\Sp}{\op{Sp}}
\newcommand{\Vol}{\op{Vol}}

\newcommand{\tVol}{\widetilde{\op{Vol}}}
\def\Xint#1{\mathchoice
{\XXint\displaystyle\textstyle{#1}}
{\XXint\textstyle\scriptstyle{#1}}
{\XXint\scriptstyle\scriptscriptstyle{#1}}
{\XXint\scriptscriptstyle\scriptscriptstyle{#1}}
\!\int}
\def\XXint#1#2#3{{\setbox0=\hbox{$#1{#2#3}{\int}$ }
\vcenter{\hbox{$#2#3$ }}\kern-.6\wd0}}
\newcommand{\bint}{\ensuremath{\Xint-}}

\numberwithin{equation}{section}

\begin{document}

\title{Spectral Geometry on Noncommutative Tori, II.\\ 
Weyl Laws}

\author{Gihyun Lee}
 \address{Institute for Mathematics, University of Potsdam, Germany}
 \email{gihyun.lee@uni-potsdam.de}

\author{Rapha\"el Ponge}
 \address{Department of Mathematics and Statistics, University of Ottawa, Canada}
 \curraddr{Department of Mathematics and Statistics, University of Wyoming, Laramie, WY, USA}
 \email{ponge.math@icloud.com}


\begin{abstract}
This paper is the second part of a series devoted to spectral geometry on noncommutative tori. By means of the Wiener--Ikehara Tauberian theorem and the properties of the zeta functions established in the first part, we obtain Weyl laws for selfadjoint elliptic pseudodifferential operators with positive principal symbol. For curved noncommutative tori these results give a Weyl law for the Laplace--Beltrami operator associated with an arbitrary Riemannian metric, in which the Riemannian volume is replaced by the spectral volume of the metric. We go further and establish local and microlocal Weyl laws for this operator. The microlocal Weyl laws lead us to a notion of quantum ergodicity for curved noncommutative tori, and we show that the flat Laplacian is not quantum ergodic. We further derive from our Weyl laws spectral asymptotics for the singular values and the positive and negative eigenvalues of negative order pseudodifferential operators, which need not be elliptic. These are the analogues for noncommutative tori of the well-known spectral asymptotics of Birman--Solomyak. In particular, we obtain a new proof of a conjecture of McDonald and the second-named author. As an application we obtain a version of Connes' trace theorem for noncommutative tori in terms of spectral measurability, which is a stronger property than the strong measurability established in earlier papers. For curved noncommutative tori this yields a version of Connes' integration formula. Finally, we relate these results to quantum ergodicity. 
\end{abstract}

\maketitle 

\tableofcontents 

\section{Introduction}
Noncommutative tori are among the most fundamental and extensively studied examples of noncommutative spaces. The noncommutative $n$-torus $\T^n_\theta$ associated with a real anti-symmetric matrix $\theta=(\theta_{jk})$ is the $C^*$-algebra $C(\T^n_\theta)$ generated by unitaries $U_1,\ldots,U_n$ satisfying $U_kU_j=e^{2\pi i\theta_{jk}}U_jU_k$. Noncommutative 2-tori, also known as irrational rotation algebras, arise naturally from irrational rotations of the circle and from the Kronecker foliations of the 2-torus, and have been a central testing ground for Connes' programme of noncommutative geometry~\cite{Co:NCG}.

Starting from the foundational work of Connes--Tretkoff~\cite{CT:Baltimore11} and Connes--Moscovici~\cite{CM:JAMS14} on the Gauss--Bonnet theorem and modular curvature, the construction of a full spectral-geometric apparatus on NC tori has been the subject of intensive research~\cite{CF:MJM19,DS:SIGMA15,FK:JNCG12,FK:JNCG15,FGK:JNCG19,LM:GAFA16,LNP:TAMS16}. A key tool in this programme is the pseudodifferential calculus on NC tori, introduced by Connes~\cite{Co:CRAS80} and Baaj~\cite{Ba:CRAS88} and developed in detail in~\cite{HLP:FC1,HLP:FC2}, together with its parametric extension constructed in~\cite{LP:FC1}.

This paper is the second part of a series devoted to spectral geometry on NC tori. The first part~\cite{LP:SG1} dealt with the noncommutative residue, the canonical trace, and the zeta functions and $\zeta$-regularized determinants of elliptic \psidos\ on $\T^n_\theta$, building on the functional calculus for elliptic \psidos\ on NC tori developed in~\cite{LP:FC1, LP:FC2}, and especially on the complex powers constructed in~\cite{LP:FC2}. In this paper we use the zeta functions to establish Weyl laws for \psidos\ on NC tori. We first obtain a Weyl law for selfadjoint elliptic \psidos\ with positive principal symbol. We then specialize this result to curved NC tori and establish microlocal and local Weyl laws for the Laplace--Beltrami operator associated with an arbitrary Riemannian metric. We further derive from it spectral asymptotics for negative order \psidos, which are the analogues for NC tori of the spectral asymptotics of Birman--Solomyak. Finally, we use these asymptotics to obtain a version of Connes' trace theorem for NC tori in terms of spectral measurability, together with a curved integration formula for curved NC tori.

\subsection{Novelty of the paper}
Several features distinguish the present approach. First, we obtain the analogues for NC tori of the spectral asymptotics of Birman--Solomyak for negative order \psidos, which need not be elliptic. For the positive and negative eigenvalues of selfadjoint operators this gives a new proof of a conjecture of McDonald and the second-named author~\cite{MP:AIM23}. Unlike the earlier results on such asymptotics~\cite{LZ:arXiv26, SXZ:JFA23, Zh:arXiv26}, which rely on the $C^*$-algebraic approach to the principal symbol, our proof remains within the pseudodifferential calculus. Another proof will be given in~\cite{Po:curvedQT}. As an application we obtain a version of Connes' trace theorem for NC tori in terms of spectral measurability. This is a stronger property than the strong measurability established in earlier papers~\cite{MP:AIM23, Po:JMP20}. For curved NC tori this includes a curved integration formula. 

Second, for curved NC tori the leading spectral asymptotics are governed by the \emph{spectral volume} $\tVol_g(\T^n_\theta)$ of~\cite{Po:JMP20}, and not by the Riemannian volume $\Vol_g(\T^n_\theta)$. The two coincide when the metric is self-compatible, i.e., its entries pairwise commute, but differ in general. Beyond the counting asymptotics we establish genuinely \emph{microlocal} Weyl laws, of which the local Weyl laws and the Weyl law for the counting function are special cases. The local Weyl laws further extend to elliptic \psidos\ that are selfadjoint with respect to a smooth density. 

Finally, the microlocal Weyl laws lead us to a notion of quantum ergodicity for curved NC tori. We show that the flat Laplacian is not quantum ergodic, and we raise the question of determining the Riemannian metrics whose Laplace--Beltrami operators are quantum ergodic. We also relate the NC integral to quantum ergodicity.

\subsection{Weyl law}
Let $\nu$ be a smooth density, i.e., a positive invertible element of $C^\infty(\T^n_\theta)$, and let $P\in\Psi^w(\T^n_\theta)$, $w>0$, be an elliptic \psido\ with principal symbol $\rho_w(\xi)$. We assume that $P$ is selfadjoint with respect to the inner product $\acoup{u}{v}_\nu=\tau[v^*\nu u]$ and that its principal symbol is positive, i.e., $\rho_w(\xi)$ has positive spectrum for all $\xi\neq 0$. In this case the spectrum of $P$ consists of real eigenvalues $\lambda_0(P)\leq \lambda_1(P)\leq \cdots$ that are bounded from below. We let $N(P;\lambda)=\#\{j;\,\lambda_j(P)<\lambda\}$ be its counting function.

\begin{theoremalph}[see Theorems~\ref{thm:NCRes.Weyls-law} and~\ref{thm:Weyl.Weyls-law-density}]\label{thm:Intro.Weyl}
Under the above assumptions, $P$ satisfies the Weyl law
\begin{equation*}
N(P;\lambda) \sim \frac{1}{n}\biggl(\int_{\bS^{n-1}}\tau\bigl[\rho_w(\xi)^{-n/w}\bigr]d\xi\biggr)\lambda^{n/w} \qquad\text{as}\ \lambda\to\infty.
\end{equation*}
\end{theoremalph}

The proof relies on applying the Wiener--Ikehara Tauberian theorem to the zeta function $\zeta(P;z)=\Tr[P^{-z}]$, whose first pole and residue are determined in~\cite{LP:SG1}. Note that the leading term does not depend on the density $\nu$. 

Without the positivity assumption on the principal symbol, we have Weyl laws for the positive and negative eigenvalues of $P$ (Theorem~\ref{thm:NCRes.positive-and-negative-Weyls-law}). Namely, if $N^\pm(P;\lambda)$ are the counting functions of the positive/negative eigenvalues of $P$, then
\begin{equation*}
 \lim_{\lambda \rightarrow \infty} \lambda^{-\frac{n}{w}}N^\pm(P;\lambda) = \frac{1}{n} \int_{\bS^{n-1}}\tau\Big[\big(\nu^{\frac12}\rho_w(\xi)^{-1}\nu^{-\frac12}\big)_\pm^{\frac{n}{w}}\Big]d\xi, 
\end{equation*}
where $a_\pm:=\frac12(|a|\pm a)$ are the positive and negative parts of a selfadjoint element $a\in C^\infty(\T^n_\theta)$. 

For the conformally perturbed Laplacians of NC 2-tori and 4-tori this Weyl law was obtained by Fathizadeh--Khalkhali~\cite{FK:LMP13, FK:JNCG15}.

\subsection{Weyl laws for Laplace--Beltrami operators}
We specialize and refine the above Weyl laws to the setting of curved NC tori. Given a Riemannian metric $g=(g_{ij})$ on $\T^n_\theta$ in the sense of~\cite{HP:JGP20} (see also~\cite{Ro:SIGMA13}), the associated Laplace--Beltrami operator $\Delta_g$ is a second order elliptic differential operator with principal symbol $\nu(g)^{-\frac12}|\xi|_g^2\nu(g)^{\frac12}$, where $\nu(g)$ is the Riemannian density of $g$. It is selfadjoint and non-negative with respect to the inner product $\acoup{u}{v}_{\nu(g)}=\tau[v^*\nu(g)u]$. 

The spectral asymptotics of $\Delta_g$ involve the \emph{Weyl density} and the \emph{spectral volume},
\begin{equation*}
 \tilde{\nu}(g):=\int_{\bS^{n-1}}|\xi|_g^{-n}\,\hat{d}\xi , \qquad \tVol_g(\T^n_\theta):=(2\pi)^n\tau\big[\tilde{\nu}(g)\big], 
\end{equation*}
where $\hat{d}\xi$ is the normalized surface measure of $\bS^{n-1}$. The Weyl density is the spectral Riemannian density of~\cite{Po:JMP20} (see also~\cite{SZ:SPMJ24}). If $g$ is self-compatible, then $\tilde{\nu}(g)=\nu(g)$ (see Proposition~\ref{prop:Curved.spectral-density}), and so the spectral volume agrees with the Riemannian volume $\Vol_g(\T^n_\theta)=(2\pi)^n\tau[\nu(g)]$. In general, the two densities may differ. 

More precisely, we have the following Weyl law.

\begin{theoremalph}[see Theorem~\ref{thm:Curved.Weyl}]\label{thm:Intro.LB-Weyl}
The Laplace--Beltrami operator $\Delta_g$ satisfies the Weyl law
\begin{equation*}
 N(\Delta_g;\lambda)\sim c(n)\,\tVol_g(\T^n_\theta)\,\lambda^{\frac{n}2} \quad \text{as}\ \lambda\to\infty, \qquad c(n):=(2\pi)^{-n}|\mathbb{B}^n|. 
\end{equation*}
In particular, if $g$ is self-compatible, then 
\begin{equation*}
 N(\Delta_g;\lambda)\sim c(n)\Vol_g(\T^n_\theta)\lambda^{\frac{n}2} \qquad \text{as}\ \lambda\to\infty. 
\end{equation*}
\end{theoremalph}

This Weyl law is a special case of Theorem~\ref{thm:Intro.Weyl}, and it only involves the eigenvalues of $\Delta_g$. On a closed Riemannian manifold finer information is provided by the local Weyl law (see, e.g.,~\cite{Ho:AM68}) and the microlocal Weyl law (see, e.g.,~\cite{CdV:CMP85, Ze:DMJ87}), which describe how the eigenfunctions of the Laplacian are distributed on average, over the manifold and in phase space, respectively. This is obtained by testing the eigenfunctions against functions in the local case, and against zeroth order \psidos\ in the microlocal case. We have the following analogues of these laws for curved NC tori.

\begin{theoremalph}[see Theorem~\ref{thm:Curved.microlocal-Weyl} and Corollary~\ref{cor:Curved.local-Weyl}]\label{thm:Intro.LB-microlocal}
Let $(e_\ell)$ be any orthonormal eigenbasis of $\Delta_g$.
\begin{enumerate}
 \item \emph{(Microlocal Weyl law.)} For every $A\in \Psi^0(\T^n_\theta)$ with principal symbol $\rho_0(\xi)$,
\begin{equation*}
 \lim_{\lambda\to\infty}\lambda^{-\frac{n}2}\!\!\!\sum_{\lambda_\ell(\Delta_g)<\lambda}\!\!\acoup{Ae_\ell}{e_\ell}_{\nu(g)} = \frac{1}{n}\int_{\bS^{n-1}}\tau\big[\rho_0(\xi)\nu(g)^{-\frac12}|\xi|_g^{-n}\nu(g)^{\frac12}\big]{d}\xi . 
\end{equation*}
 \item \emph{(Local Weyl law.)} For every $a\in C^\infty(\T^n_\theta)$,
\begin{equation*}
 \lim_{\lambda\to\infty}\lambda^{-\frac{n}2}\!\!\!\sum_{\lambda_\ell(\Delta_g)<\lambda}\!\!\tau\big[a|e_\ell|^2\nu(g)\big] = (2\pi)^n c(n)\tau\big[a\,\nu(g)^{-\frac12}\tilde{\nu}(g)\nu(g)^{\frac12}\big], 
\end{equation*}
where we have set $|e_\ell|^2:=e_\ell e_\ell^*$. 
\end{enumerate}
\end{theoremalph}

The local Weyl law is obtained by applying the microlocal Weyl law to the operators of left multiplication by elements of $C^\infty(\T^n_\theta)$. Both laws can be reformulated in terms of the Ces\`aro means of $\acoup{Ae_\ell}{e_\ell}_{\nu(g)}$ along the eigenbasis (see Theorem~\ref{thm:Curved.microlocal-Weyl-2} and Corollary~\ref{cor:Curved.local-Weyl-2}).

For the Laplacian of a closed Riemannian manifold the microlocal Weyl law is a key ingredient in the proof of the quantum ergodicity theorem of Shnirelman~\cite{Sn:UMN74}, Zelditch~\cite{Ze:DMJ87}, and Colin de Verdi\`ere~\cite{CdV:CMP85}. The microlocal Weyl law gives the convergence of the Ces\`aro means of $\acoup{Ae_\ell}{e_\ell}_{\nu(g)}$. We say that $\Delta_g$ is \emph{quantum ergodic} when, for every orthonormal eigenbasis, the numbers $\acoup{Ae_\ell}{e_\ell}_{\nu(g)}$ themselves converge to the same limit along a subset of indices of density one, for all $A\in \Psi^0(\T^n_\theta)$ (see Definition~\ref{def:Curved.QE}). 

We show that the flat Laplacian is not quantum ergodic (Proposition~\ref{prop:Curved.flat-not-QE}). This holds although $\acoup{aU^k}{U^k}=\tau[a]$ for all $a\in C^\infty(\T^n_\theta)$ and $k\in \Z^n$, i.e., for the eigenbasis $(U^k)_{k\in \Z^n}$ there is no need to average when testing against elements of $C^\infty(\T^n_\theta)$. This raises the question of determining the Riemannian metrics on $\T^n_\theta$ whose Laplace--Beltrami operators are quantum ergodic (Question~\ref{ques:Curved.QE}).

\subsection{Spectral asymptotics for negative order \psidos}
One of the main results of this paper is the following analogue for NC tori of the well-known spectral asymptotics of Birman--Solomyak~\cite{BS:VLU77, BS:VLU79, BS:SMJ79} for negative order \psidos\ on closed manifolds. In what follows, if $Q$ is a compact operator, we denote by 
\begin{equation*}
 \mu_0(Q)\geq \mu_1(Q)\geq \cdots 
\end{equation*}
its singular values, i.e., the eigenvalues of $|Q|=\sqrt{Q^*Q}$ counted with multiplicity. If $Q$ is selfadjoint, we further denote by 
\begin{equation*}
 \lambda_0^\pm(Q)\geq \lambda_1^\pm(Q)\geq \cdots 
\end{equation*}
its positive/negative eigenvalues counted with multiplicity, i.e., $\lambda_j^\pm(Q)=\mu_j(Q_\pm)$, where $Q_\pm:=\frac12(|Q|\pm Q)$ are the positive and negative parts of $Q$. 

\begin{theoremalph}[see Theorem~\ref{thm:Weyl.negative-order}]\label{thm:Intro.negative-order}
 Let $Q\in \Psi^{-m}(\T^n_\theta)$, $m>0$, have principal symbol $\rho_{-m}(\xi)$, and set $p=nm^{-1}$. Then 
 \begin{equation*}
 \lim_{j\rightarrow \infty} j^{\frac1p}\mu_j(Q)= \bigg( \frac{1}{n} \int_{\bS^{n-1}}\tau\big[ \left|\rho_{-m}(\xi)\right|^{p}\big]d\xi \bigg)^{\frac1p}. 
\end{equation*}
If $Q^*=Q$, then 
 \begin{equation*}
 \lim_{j\rightarrow \infty} j^{\frac1p}\lambda_j^\pm(Q)= \bigg( \frac{1}{n} \int_{\bS^{n-1}}\tau\big[ \rho_{-m}(\xi)_\pm^{p}\big]d\xi \bigg)^{\frac1p}.  
\end{equation*}
\end{theoremalph}

The asymptotics for the positive and negative eigenvalues of selfadjoint operators were conjectured by Edward McDonald and the second-named author~\cite[Conjecture~7.1]{MP:AIM23}. A proof based on the $C^*$-algebraic approach to the principal symbol of~\cite{MSZ:MA19, SZ:JOT18} was recently given by Zhang~\cite{Zh:arXiv26}. In particular, the results of~\cite[Section~7]{MP:AIM23}, which were stated under that conjecture, hold unconditionally. Theorem~\ref{thm:Intro.negative-order} also includes the singular value asymptotics of arbitrary negative order \psidos, which need not be selfadjoint. Our approach is different. It follows the approach of~\cite{Po:JNCG23} to Birman--Solomyak's asymptotics on closed manifolds. It remains within the pseudodifferential calculus, and combines the Weyl law of Theorem~\ref{thm:Intro.Weyl} with the perturbation theory of Birman--Solomyak~\cite{BS:JFAA70, BS:Book} and the Birman--Koplienko--Solomyak inequality~\cite{BKS:IVUZM75}.

\subsection{Connes' trace theorem}
The spectral asymptotics of Theorem~\ref{thm:Intro.negative-order} have a direct application to Connes' integration. In the framework of noncommutative geometry the role of the integral is played by positive normalized traces on the weak trace class $\sL_{1,\infty}$, and more especially Dixmier traces (see~\cite{Co:NCG}). An operator $A\in \sL_{1,\infty}$ is called \emph{strongly measurable} if all these traces take the same value on $A$. This value is the \emph{NC integral} $\bint A$. A selfadjoint operator $A\in \sL_{1,\infty}$ is called \emph{spectrally measurable} if the limits $\lim_{j\rightarrow \infty}j\lambda_j^\pm(A)$ both exist, and an arbitrary operator in $\sL_{1,\infty}$ is called spectrally measurable if its real and imaginary parts are spectrally measurable. Spectral measurability implies strong measurability, but the converse does not hold (see Section~\ref{sec:trace-theorem}). 

\begin{theoremalph}[see Theorem~\ref{thm:trace.trace-theorem}]\label{thm:Intro.trace-theorem}
 Let $Q\in \Psi^{-n}(\T^n_\theta)$ have principal symbol $\rho_{-n}(\xi)$. Then $Q$ and $|Q|$ are spectrally measurable, and we have
 \begin{gather*}
 \bint Q=\frac{1}{n}\Res[Q]=\frac{1}{n}\int_{\bS^{n-1}}\tau\big[\rho_{-n}(\xi)\big]d\xi, \\ 
 \bint |Q|= \frac{1}{n}\int_{\bS^{n-1}}\tau\big[ \left|\rho_{-n}(\xi)\right|\big]d\xi, 
\end{gather*}
where $\Res$ is the noncommutative residue.  
\end{theoremalph}

The strong measurability of the operators in $\Psi^{-n}(\T^n_\theta)$ and the formula for $\bint Q$ were established in~\cite{Po:JMP20} (see also~\cite{FK:LMP13, FK:JNCG15, MSZ:MA19}). Theorem~\ref{thm:Intro.trace-theorem} refines these results in the sense that it provides spectral measurability, which is a stronger notion of measurability. 

For curved NC tori Theorem~\ref{thm:Intro.trace-theorem} implies that, for every $A\in \Psi^0(\T^n_\theta)$, the operator $A\Delta_g^{-\frac{n}2}$ is spectrally measurable on $L_2(\T^n_\theta;\nu(g))$, and its NC integral is the limit in the microlocal Weyl law of Theorem~\ref{thm:Intro.LB-microlocal} (see Proposition~\ref{cor:trace.curved}). In particular, we obtain the curved integration formula, 
\begin{equation*}
 \bint a^\circ\Delta_g^{-\frac{n}{2}}=c(n)(2\pi)^n\tau\big[a\tilde{\nu}(g)\big], \qquad a\in C^\infty(\T^n_\theta), 
\end{equation*}
where $a^\circ=\nu(g)^{-\frac12}a\nu(g)^{\frac12}$ (see Corollary~\ref{cor:trace.curved-integration}). Thus, the NC integral recaptures the Weyl density and the spectral volume. This refines the curved integration formula of~\cite{Po:JMP20} in the sense that it provides spectral measurability. 

These results relate Connes' integration to quantum ergodicity. Namely, the limit of the Ces\`aro means of $\acoup{Ae_\ell}{e_\ell}_{\nu(g)}$, against which quantum ergodicity is tested, is the normalized NC integral $\big(\bint \Delta_g^{-\frac{n}{2}}\big)^{-1}\bint A\Delta_g^{-\frac{n}{2}}$. In addition, we show that, for any bounded operator $A$, if the Ces\`aro means of $\acoup{Ae_\ell}{e_\ell}_{\nu(g)}$ converge, then all the Dixmier traces take the same value on $A\Delta_g^{-\frac{n}{2}}$, and the normalized NC integral is the limit of these Ces\`aro means (see Proposition~\ref{prop:trace.Cesaro}). The proof of this result does not involve the noncommutative residue. 

\subsection{Organization of the paper}
Section~\ref{sec:background} reviews the background on NC tori, \psidos, and complex powers, and recalls from~\cite{LP:SG1} the results on the noncommutative residue and zeta functions that are needed in this paper. Section~\ref{sec:Weyl-elliptic} establishes Weyl laws for selfadjoint elliptic \psidos, first for operators with positive principal symbols, and then for the positive and negative eigenvalues of operators whose principal symbols need not be positive. Section~\ref{sec:Curved} deals with curved NC tori. After recalling the main facts on Riemannian metrics, Laplace--Beltrami operators and the spectral volume, it establishes the Weyl law for the Laplace--Beltrami operator and its local and microlocal refinements. It then introduces quantum ergodicity for curved NC tori and shows that the flat Laplacian is not quantum ergodic. Section~\ref{sec:Weyl.negative-order} uses the Weyl laws of Section~\ref{sec:Weyl-elliptic} to obtain spectral asymptotics for negative order \psidos. Section~\ref{sec:trace-theorem} uses these asymptotics to establish a version of Connes' trace theorem for NC tori in terms of spectral measurability. It also establishes a curved integration formula for curved NC tori and relates the NC integral to quantum ergodicity.

\subsection*{Acknowledgements}
The first-named author acknowledges the support of BK21 PLUS SNU, Mathematical Sciences Division (South Korea). The research of the second-named author was partially supported by NSFC grant No.~11971328 (China). The authors thank Magnus Goffeng, Eva-Maria Hekkelman, Dmitry Jakobson, Edward McDonald, Grigori Rozenblum, and Alex Strohmaier for discussions related to the subject matter of this paper.

\subsection*{Use of AI tools}
The proofs of Propositions~\ref{prop:Curved.flat-not-QE} and~\ref{prop:trace.Cesaro} were obtained with the help of Claude (Anthropic), which was also used to help draft and edit parts of the text. All statements and proofs were thoroughly verified by the authors, who take full responsibility for the content of the paper.

\section{Background}\label{sec:background}
We recall the definitions, notation, and results that are needed in this paper. We refer to~\cite{HLP:FC1,HLP:FC2} for the \psido\ calculus on NC tori, to~\cite{LP:FC1,LP:FC2} for the resolvent and complex powers of elliptic \psidos, and to~\cite{LP:SG1} for the noncommutative residue and zeta functions.

\subsection{Noncommutative tori}\label{subsec:bg.NCtori}
Let $\theta=(\theta_{jk})$ be a real anti-symmetric $n\times n$-matrix ($n\geq 2$). The \emph{noncommutative $n$-torus} $C(\T^n_\theta)$ is the $C^*$-algebra generated by unitaries $U_1,\ldots,U_n$ subject to
\begin{equation*}
U_kU_j = e^{2\pi i\theta_{jk}}U_jU_k, \qquad j,k=1,\ldots,n.
\end{equation*}
For $\theta=0$ this is the $C^*$-algebra $C(\T^n)$ of continuous functions on the ordinary torus. The \emph{smooth noncommutative torus} is the subalgebra,
\begin{equation*}
C^\infty(\T^n_\theta) = \biggl\{\sum_{k\in\Z^n}u_kU^k;\;(u_k)_{k\in\Z^n}\in\cS(\Z^n)\biggr\}, \qquad U^k := U_1^{k_1}\cdots U_n^{k_n}.
\end{equation*}
This is a nuclear Fréchet $*$-algebra, closed under holomorphic functional calculus~\cite{Co:AdvM81}. The derivations $\delta_j$ defined by $\delta_j(U_l)=\delta_{jl}U_j$ play the role of $\frac{1}{i}\partial_{x_j}$ on $C^\infty(\T^n)$ and generate a strongly continuous $*$-action $\alpha_s(U^k)=e^{is\cdot k}U^k$ of $\R^n$ on $C(\T^n_\theta)$.

Let $\tau:C(\T^n_\theta)\rightarrow \C$ be the standard trace defined by $\tau(U^k)=\delta_{k,0}$. The GNS construction for $\tau$ yields the \emph{$L_2$-space} $L_2(\T^n_\theta)$, a Hilbert space with orthonormal basis $(U^k)_{k\in\Z^n}$ and inner product,
\begin{equation}  \label{eq:NCtori.cAtheta-innerproduct}
\acoup{u}{v}=\tau(uv^*).
\end{equation}
The norm of $L_2(\T^n_\theta)$ is denoted $\|\cdot\|_0$. Every $u\in L_2(\T^n_\theta)$ has a Fourier series $u=\sum_{k\in\Z^n}u_kU^k$ converging in $L_2(\T^n_\theta)$. The topological dual $\scD'(\T^n_\theta)$ of $C^\infty(\T^n_\theta)$, equipped with the strong topology, provides the space of \emph{distributions} on $\T^n_\theta$.

The \emph{Sobolev spaces} $W_2^s(\T^n_\theta)$, $s\in\R$, are defined by
\begin{equation*}
W_2^s(\T^n_\theta) = \bigl\{u=\textstyle\sum u_kU^k\in\scD'(\T^n_\theta);\;\sum_{k\in\Z^n}(1+|k|^2)^s|u_k|^2<\infty\bigr\},
\end{equation*}
with $\|u\|_s^2=\sum_k(1+|k|^2)^s|u_k|^2$. One has $C^\infty(\T^n_\theta)=\bigcap_{s\in\R}W_2^s(\T^n_\theta)$ and $\scD'(\T^n_\theta)=\bigcup_{s\in\R}W_2^s(\T^n_\theta)$.
\subsection{Pseudodifferential operators on NC tori}\label{subsec:bg.PsiDOs}
A $C^\infty$-map $\rho:\Rn \rightarrow C^\infty(\T^n_\theta)$ is a \emph{standard symbol of order $m\in\R$} if
\begin{equation*}
\|\delta^\alpha\partial_\xi^\beta\rho(\xi)\| \leq C_{\alpha\beta}(1+|\xi|)^{m-|\beta|} \qquad \forall\xi\in\R^n,
\end{equation*}
for all multi-orders $\alpha$, $\beta$. We denote by $\stS^m(\T^n_\theta\times\R^n)$ the space of such symbols. Furthermore, the space $\stS^{-\infty}(\T^n_\theta\times\Rn)$ consists of $C^\infty$-maps $\rho:\Rn \rightarrow C^\infty(\T^n_\theta)$ such that, for all $N\geq 0$ and multi-orders $\alpha, \beta$, there is $C_{N\alpha\beta}>0$ such that
\begin{equation*}
\|\delta^\alpha\partial_\xi^\beta\rho(\xi)\| \leq C_{N\alpha\beta}(1+|\xi|)^{-N} \qquad \forall\xi\in\R^n.
\end{equation*}
Equivalently, we have $\stS^{-\infty}(\T^n_\theta\times\Rn) = \bigcap_{m\in\R}\stS^m(\T^n_\theta\times\Rn)$.

The \emph{\psido} associated with $\rho\in\stS^m(\T^n_\theta\times\Rn)$ is
\begin{equation}
P_\rho u = (2\pi)^{-n}\iint e^{is\cdot\xi}\rho(\xi)\alpha_{-s}(u)\,ds\,d\xi, \qquad u\in C^\infty(\T^n_\theta), \label{eq:Intro.quantization}
\end{equation}
where the integral is an oscillating integral. Equivalently,
\begin{equation*}
 P_\rho\Bigl(\sum_{k\in\Z^n} u_kU^k\Bigr)=\sum_{k\in\Z^n} u_k\rho(k)U^k, \qquad\text{so that}\quad \rho(k)=P_\rho(U^k)(U^k)^{-1},\ k\in\Z^n.
\end{equation*}
The operator $P_\rho$ extends continuously to $P_\rho:W_2^{s+m}(\T^n_\theta)\to W_2^s(\T^n_\theta)$ for all $s\in\R$. If $m\leq 0$, then $P_\rho$ is bounded on $L_2(\T^n_\theta)$. If $m<-n$, then $P_\rho$ is trace-class.

A smooth map $\rho: \Rn\setminus 0 \rightarrow C^\infty(\T^n_\theta)$ is called \emph{homogeneous of degree $q\in\C$} if we have $\rho(t\xi) = t^q\rho(\xi)$ for all $\xi\in\Rn\setminus 0$ and $t>0$. We denote by $S_q(\T^n_\theta\times\Rn)$ the space of such maps. A \emph{classical symbol of order $q\in\C$} is an element $\rho(\xi)\in\stS^{\Re q}(\T^n_\theta\times\R^n)$ admitting an asymptotic expansion,
\begin{equation*}
\rho(\xi)\sim\sum_{j\geq 0}\rho_{q-j}(\xi), \qquad \rho_{q-j}\in S_{q-j}(\T^n_\theta\times\Rn),
\end{equation*}
in the sense that $\|\delta^\alpha\partial_\xi^\beta(\rho-\sum_{j<N}\rho_{q-j})(\xi)\|\leq C_{N\alpha\beta}|\xi|^{\Re q-N-|\beta|}$ for $|\xi|\geq 1$. We denote by $S^q(\T^n_\theta\times\R^n)$ the space of such symbols. The corresponding class of \psidos\ is $\Psi^q(\T^n_\theta)$. If $P=P_\rho$ is such an operator, then $\rho_q(\xi)$ is called the \emph{principal symbol} of $P$. We also denote by $\Psi^{-\infty}(\T^n_\theta)$ the class of \psidos\ $P_\rho$ with $\rho\in\stS^{-\infty}(\T^n_\theta\times\Rn)$.

\begin{proposition}[see {\cite[Prop.~7.6]{HLP:FC2}}] \label{prop:PsiDOs.composition}
For $i=1,2$, let $P_i\in\Psi^{q_i}(\T^n_\theta)$, $q_i\in\C$, have principal symbol $\rho_{i,q_i}(\xi)$. Then $P_1P_2$ is an operator in $\Psi^{q_1+q_2}(\T^n_\theta)$ with principal symbol $\rho_{1,q_1}(\xi)\rho_{2,q_2}(\xi)$.
\end{proposition}

In what follows, by a formal adjoint of a linear operator $P:C^\infty(\T^n_\theta) \rightarrow C^\infty(\T^n_\theta)$ we mean a linear operator $P^*:C^\infty(\T^n_\theta) 
\rightarrow C^\infty(\T^n_\theta)$ such that
\begin{equation*}
 \acoup{P^*u}{v}=\acoup{u}{Pv} \qquad \text{for all}\ u,v\in C^\infty(\T^n_\theta). 
\end{equation*}
If it exists the formal adjoint is unique. 

\begin{proposition}[see {\cite[Prop.~8.3]{HLP:FC2}}] \label{prop:PsiDOs.adjoint}
Let $P\in\Psi^q(\T^n_\theta)$, $q\in\C$, have principal symbol $\rho_q(\xi)$. Then $P$ has a formal adjoint $P^*$, which is
an operator in $\Psi^{\bar q}(\T^n_\theta)$ with principal symbol $\rho_q(\xi)^*$. 
\end{proposition}

We say that an operator $P\in\Psi^q(\T^n_\theta)$ is \emph{elliptic} when its principal symbol $\rho_q(\xi)$ is invertible for all $\xi\neq 0$. Any elliptic operator  $P\in\Psi^q(\T^n_\theta)$ satisfies \emph{elliptic regularity}, i.e., $Pu\in W_2^s(\T^n_\theta)$ implies $u\in W_2^{s+\Re q}(\T^n_\theta)$. In addition, if $\Re q>0$, then $P$ is a closed densely-defined Fredholm operator on $L_2(\T^n_\theta)$ with domain $W_2^{\Re q}(\T^n_\theta)$.

\subsection{Elliptic operators and complex powers}\label{subsec:bg.Powers}
Let $P\in\Psi^w(\T^n_\theta)$, $w>0$, be an elliptic \psido\ with principal symbol $\rho_w(\xi)$. The \emph{elliptic parameter set},
\begin{equation*}
\Theta(P) = \C^*\setminus\biggl[\bigcup_{\xi\in\R^n\setminus 0}\Sp(\rho_w(\xi))\biggr],
\end{equation*}
is an open cone. When $\Theta(P)\neq\emptyset$ the spectrum of $P$ is discrete. Removing from $\Theta(P)$ all rays through eigenvalues gives a cone $\check\Theta(P)$. This is an open cone, since any closed cone $\Theta'$ such that $\Theta'\setminus\{0\}\subseteq\Theta(P)$ contains at most finitely many eigenvalues of $P$ (see~\cite[Thm.~4.34]{LP:FC2}). In what follows we set $r_0=\dist(0,\Sp(P)\cap\C^*)$. 

\begin{proposition}[see {\cite[Prop.~12.10]{HLP:FC2}}] \label{prop:Spectral.spectrum-P}
 There are only two possibilities for the spectrum of $P$. Either $\Sp(P)$ is all of $\C$, or it is a discrete set consisting of isolated eigenvalues with finite multiplicity. 
 \end{proposition}

If $P$ is selfadjoint, then its spectrum is real, and so we are in the second case. In addition, there is an orthonormal basis $(e_\ell)_{\ell\geq 0}$ of $L_2(\T^n_\theta)$ such that $e_\ell\in C^\infty(\T^n_\theta)$ and $Pe_\ell=\lambda_\ell e_\ell$ with $|\lambda_\ell|\rightarrow \infty$ as $\ell\rightarrow \infty$ (see~\cite[Prop.~12.11]{HLP:FC2}). In particular, the spectrum of $P$ is unbounded.
 
Recall that the generalized eigenspace $E_\lambda(P)=\bigcup_{\ell\geq 1}\ker(P-\lambda)^\ell$ is finite-dimensional and lies in $C^\infty(\T^n_\theta)$ for each $\lambda\in\Sp(P)$. The Riesz projection $\Pi_\lambda(P)=\frac{1}{2\pi i}\int_{|\zeta-\lambda|=r}(\zeta-P)^{-1}d\zeta$ is a smoothing operator and the projection onto $E_\lambda(P)$ along $E_{\bar\lambda}(P^*)^\perp$. The \emph{partial inverse} $P^{-1}$, which inverts $P$ on $E_0(P^*)^\perp$ and annihilates $E_0(P)$, lies in $\Psi^{-w}(\T^n_\theta)$.

We shall also need the notion of holomorphic families of \psidos. Let $\Omega\subseteq\C$ be open. A family $\rho(z)$, $z\in\Omega$, in $S^\bullet(\T^n_\theta\times\R^n)$ is \emph{holomorphic} when: (i) its order $w(z)$ is holomorphic on $\Omega$; (ii) $\rho(z)$ is holomorphic in $C^\infty(\T^n_\theta\times\R^n)$; and (iii) $\rho(z)\sim\sum_{j\geq 0}\rho_j(z)$ with $\rho_j(z)\in S_{w(z)-j}(\T^n_\theta\times\R^n)$, in the sense that for every compact $K\subseteq\Omega$ and $N\geq 0$,
\begin{equation*}
\Bigl\|\delta^\alpha\partial_\xi^\beta\Bigl(\rho(z)-\textstyle\sum_{j<N}\rho_j(z)\Bigr)(\xi)\Bigr\| \leq C_{NK\alpha\beta}|\xi|^{\Re w(z)-N-|\beta|} \quad\forall(z,\xi)\in K\times\{|\xi|\geq 1\}.
\end{equation*}
A family $P(z)\in\Psi^\bullet(\T^n_\theta)$ is holomorphic when it arises via~(\ref{eq:Intro.quantization}) from a holomorphic family of symbols.

Assume that $\Theta(P)\neq \emptyset$. Fix a ray $L_\phi=\{\arg\lambda=\phi\}\subseteq\check\Theta(P)$ and let $\lambda_\phi^z=|\lambda|^ze^{iz\arg_\phi\lambda}$ be the associated determination of $\lambda^z$, where $\arg_\phi:\C^*\setminus L_\phi\to(\phi-2\pi,\phi)$. For the keyhole contour $\Gamma=\Gamma(\phi,\phi-2\pi,r)$ (running from $\infty$ along $L_\phi$ to a small circle of radius $r$ about $0$, then back to $\infty$ along $L_{\phi-2\pi}$) with $r<r_0$, define
\begin{equation*}
P_\phi^z := \frac{i}{2\pi}\int_\Gamma\lambda_\phi^z(P-\lambda)^{-1}d\lambda, \qquad \Re z<0.
\end{equation*}
This extends to all $z\in\C$ by
\begin{equation*}
P_\phi^z:=P^kP_\phi^{z-k},
\end{equation*}
for any integer $k>\Re z$. The extension is consistent by the semigroup property. In what follows, for $k\in \N$ we denote by $P^{-k}$ the partial inverse of $P^k$, i.e., $P^{-k}=(P^{-1})^k$. For the extension to positive integers, $P_\phi^\ell=(1-\Pi_0(P))P^\ell$ for $\ell\in\N_0$, so $P_\phi^0=1-\Pi_0(P)$.
\begin{theorem}[{\cite[Thm.~7.17]{LP:FC2}}]\label{thm:powers.complex-powers}
The following hold.
\begin{enumerate}
\item $P_\phi^{z_1+z_2}=P_\phi^{z_1}P_\phi^{z_2}$ for all $z_1,z_2\in\C$.
\item $P_\phi^{-k}=P^{-k}$ for all $k\in\N$.
\item $P_\phi^z$, $z\in\C$, is a holomorphic family in $\Psi^\bullet(\T^n_\theta)$ of order $wz$.
\item For every $z\in \C$, the principal symbol of $P_\phi^z$ is $\rho_w(\xi)_\phi^z$.
\end{enumerate}
\end{theorem}

When the ray $L_\pi=\{\arg\lambda=\pi\}$ is contained in $\check\Theta(P)$ we set $P^z:=P_\pi^z$. For any elliptic $P\in\Psi^w(\T^n_\theta)$, its absolute value $|P|=(P^*P)^{1/2}$ is a positive selfadjoint elliptic \psido\ of order $w$ with principal symbol $|\rho_w(\xi)|$~\cite[Thm.~7.5]{LP:FC1}, and $\check\Theta(|P|)=\C\setminus[0,\infty)$:

\begin{corollary}[{\cite[Prop.~7.25]{LP:FC2}}]\label{cor:powers.absolute-value}
$|P|^z$, $z\in\C$, is a holomorphic family in $\Psi^\bullet(\T^n_\theta)$ of order $wz$ with principal symbol $|\rho_w(\xi)|^z$.
\end{corollary}

\subsection{Noncommutative residue and zeta functions}\label{subsec:bg.zeta}
We recall from~\cite{LP:SG1} the results on the noncommutative residue and zeta functions that are used in this paper. In what follows we set 
\begin{equation*}
 \Psi^\Z(\T^n_\theta):= \bigcup_{q\in \Z}\Psi^q(\T^n_\theta). 
\end{equation*}
If $P\in\Psi^m(\T_\theta^n)$, $m\in\Z$, $m\geq-n$, has symbol $\rho(\xi)\sim\sum_{j\geq 0}\rho_{m-j}(\xi)$, we set
\begin{equation*}
c_P = \int_{\bS^{n-1}} \rho_{-n}(\xi) d\xi\in C^\infty(\T_\theta^n) .
\end{equation*}
If $P$ has integer order $<-n$, we set $c_P = 0$. Following~\cite{LNP:TAMS16, Po:SIGMA20} the \emph{noncommutative residue} functional $\Res: \Psi^\Z(\T^n_\theta)\rightarrow \C$ is defined by
\begin{equation} \label{eq:NCresidue.NCresidue-definition}
\Res[P] = \tau[c_P], \qquad P\in \Psi^\Z(\T^n_\theta). 
\end{equation}

Let $P\in \Psi^w(\T^n_\theta)$, $w>0$, be an elliptic \psido\ with principal symbol $\rho_w(\xi)$. We assume that $\Theta(P)\neq \emptyset$ and let $L_\phi$ be a ray contained in $\check{\Theta}(P)$. In addition, let $A\in\Psi^q(\T^n_\theta)$, $q\in\C$. If $\Re z>w^{-1}(n+\Re q)$, then $AP_\phi^{-z}$ is a \psido\ of order $q-wz$ with $\Re(q-wz)<-n$, and so this is a trace-class operator. 

\begin{proposition}[see {\cite[Props.~4.1 and~4.8]{LP:SG1}}]\label{prop:bg.zeta}
The function $z\rightarrow \Tr[AP_\phi^{-z}]$ is holomorphic on the half-plane $\Re z>w^{-1}(n+\Re q)$. It has a meromorphic extension $\zeta_\phi(P,A;z)$ to the whole complex plane with at worst simple pole singularities on the set $Z_{q,w}:=\{w^{-1}(q+n-j); \ j\in\N_0\}$. Moreover, for every $\sigma\in Z_{q,w}$, we have 
\begin{equation*}
 \Res_{z=\sigma} \zeta_\phi(P,A;z)= w^{-1}\Res\big[AP_\phi^{-\sigma}\big]. 
\end{equation*}
\end{proposition}

The function $\zeta_\phi(P,A;z)$ is called the \emph{generalized zeta function} of $P$ and $A$. For $A=1$ we obtain the \emph{zeta function} $\zeta_\phi(P;z):=\zeta_\phi(P,1;z)$. Its first pole occurs at $z=nw^{-1}$. In this case $P_\phi^{-n/w}$ is a \psido\ of order $-n$ whose principal symbol is $\rho_w(\xi)^{-n/w}_\phi$ by Theorem~\ref{thm:powers.complex-powers}, and so we have (see~\cite[Rem.~4.2]{LP:SG1})
\begin{equation} \label{eq:bg.first-residue}
 \Res_{z=nw^{-1}} \zeta_\phi(P;z)= w^{-1}\Res\big[P_\phi^{-\frac{n}{w}}\big]= w^{-1} \int_{\bS^{n-1}}\tau\big[ \rho_w(\xi)_\phi^{-\frac{n}{w}}\big]d\xi.
\end{equation}
When the ray $L_\pi$ is contained in $\check{\Theta}(P)$ we denote by $\zeta(P,A;z)$ and $\zeta(P;z)$ the zeta functions corresponding to $\phi=\pi$.

\section{Weyl Laws for Elliptic \psidos}\label{sec:Weyl-elliptic}
In this section, we use the properties of the zeta functions recalled in Section~\ref{sec:background} to establish Weyl laws for positive order selfadjoint elliptic \psidos. We first deal with operators with positive principal symbols. We then establish Weyl laws for the positive and negative eigenvalues of selfadjoint elliptic \psidos\ whose principal symbols need not be positive. 

\subsection{Elliptic \psidos\ with positive principal symbols}\label{subsec:Weyl.positive-symbol}
Let $P\in \Psi^w(\T^n_\theta)$, $w>0$, be a selfadjoint elliptic \psido\ whose principal symbol $\rho_w(\xi)$ is positive, i.e., $\Theta(P)=\C\setminus [0,\infty)$. By Proposition~\ref{prop:Spectral.spectrum-P} the spectrum of $P$ consists of isolated real eigenvalues of finite multiplicities that are bounded from below. Therefore, it can be arranged as a non-decreasing sequence 
\begin{equation*}
 \lambda_0(P)\leq \lambda_1(P) \leq \lambda_2(P)\leq \cdots,
\end{equation*}
where each eigenvalue is repeated according to multiplicity. We then define the \emph{counting function} of $P$ by
\begin{equation}\label{eq:Weyl.counting-function}
 N(P;\lambda):= \#\left\{j; \ \lambda_j(P)< \lambda\right\}, \qquad \lambda\in \R. 
\end{equation}

\begin{theorem}[Weyl Law] \label{thm:NCRes.Weyls-law}
Let $P\in \Psi^w(\T^n_\theta)$, $w>0$, be a selfadjoint elliptic \psido\ whose principal symbol $\rho_w(\xi)$ is positive. Then, as $\lambda \rightarrow \infty$, we have
 \begin{equation} \label{eq:NCRes.Weyls-law}
 N(P;\lambda) \sim \frac{1}{n} \bigg( \int_{\bS^{n-1}}\tau\big[ \rho_w(\xi)^{-\frac{n}{w}}\big]d\xi \bigg) \lambda^{\frac{n}{w}}.   
\end{equation}
\end{theorem}
\begin{proof}
The projection onto the negative eigenspace of $P$ is 
\begin{equation*}
 \Pi_{-}(P)= \sum_{\substack{\lambda \in \Sp(P)\\ \lambda<0}}\Pi_{\lambda}(P). 
\end{equation*}
This is a smoothing operator. Therefore, the operator $\tilde{P}:=(1-\Pi_{-}(P))P$ is a selfadjoint operator that has the same principal symbol as $P$. Moreover, if we set $N_{-}=N(P;0)$, then we have 
\begin{equation*}
 \lambda_j(\tilde{P})= \left\{ 
 \begin{array}{cl} 
 0 & \textup{if}\ j<N_{-},\\
 \lambda_j(P) & \textup{if}\ j\geq N_{-}. 
 \end{array}\right. 
\end{equation*}
Thus, 
\begin{equation*}
 N(P;\lambda)=N(\tilde{P};\lambda) \qquad \text{for all}\ \lambda>0. 
\end{equation*}
Therefore, upon replacing $P$ by $\tilde{P}$, we may assume that $P$ has no negative eigenvalues (which we assume from now on). 

Define 
\begin{equation*}
 N^+(P;\lambda):= \#\left\{j; \ 0<\lambda_j(P)< \lambda\right\}, \qquad \lambda>0. 
\end{equation*}
Equivalently, if we set $N_0=\dim \ker P$, then 
\begin{equation} \label{eq:NCRes.counting-function-positive-eigenvalues}
 N(P;\lambda)= N^+(P;\lambda) + N_0 \qquad \text{for all}\ \lambda>0. 
\end{equation}

For $\Re z>nw^{-1}$, the operator $P^{-z}$ is trace-class, and so we have
\begin{equation*}
 \zeta(P;z)=\Tr\big[P^{-z}\big]=\sum_{\lambda_j(P)> 0}\lambda_j(P)^{-z}= \int_0^\infty \lambda^{-z} dN^+(P;\lambda). 
\end{equation*}
 Therefore, Proposition~\ref{prop:bg.zeta} ensures that the holomorphic function, 
\begin{equation*}
 \int_0^\infty \lambda^{-z} dN^+(P;\lambda)- \frac{w^{-1}}{z-nw^{-1}} \Res\big[P^{-\frac{n}{w}}\big], \qquad \Re z>nw^{-1}, 
\end{equation*}
 has a unique continuous extension to the closed half-plane $\{\Re z\geq nw^{-1}\}$. 
 
 Set $c'=\sup_{|\xi|=1}\|\rho_w(\xi)\|$. We have $\rho_w(\xi)\leq c'$, and hence $\rho_w(\xi)^{-\frac{n}{w}}\geq (c')^{-\frac{n}{w}}$ for all $\xi \in \bS^{n-1}$. Combining this with~(\ref{eq:bg.first-residue}) we get
 \begin{equation*}
 \Res \big[P^{-\frac{n}{w}}\big] =  \int_{\bS^{n-1}}\tau\big[ \rho_w(\xi)^{-\frac{n}{w}}\big]d\xi\geq (c')^{-\frac{n}{w}}\big|\bS^{n-1}\big|>0. 
\end{equation*}
Therefore, we may apply the Wiener--Ikehara Tauberian theorem (see, e.g.,~\cite[Thm.~14.1]{Sh:Springer01}) to get
\begin{equation*}
 N^+(P;\lambda) \sim \frac{1}{n} \bigg( \int_{\bS^{n-1}}\tau\big[ \rho_w(\xi)^{-\frac{n}{w}}\big]d\xi \bigg) \lambda^{\frac{n}{w}} \quad \text{as}\  \lambda\rightarrow \infty. 
\end{equation*}
Combining this with~(\ref{eq:NCRes.counting-function-positive-eigenvalues}) gives the result. 
\end{proof}

\begin{remark}\label{rmk:Weyl.FK}
 Theorem~\ref{thm:NCRes.Weyls-law} contains as special cases the Weyl laws of Fathizadeh--Khalkhali~\cite[Thm.~4.2]{FK:LMP13} and~\cite[Thm.~4.1]{FK:JNCG15} for the conformally perturbed Laplacians of NC 2-tori and 4-tori. Indeed, these Laplacians are anti-unitarily equivalent to selfadjoint second order elliptic differential operators with positive principal symbols. The Weyl laws of~\cite{FK:LMP13, FK:JNCG15} were obtained by means of heat kernel asymptotics and Karamata's Tauberian theorem. 
\end{remark}

\begin{remark}\label{rmk:NCRes.Weyls-law-eigenvalues}
 In terms of the eigenvalues $\lambda_j(P)$ the Weyl law~(\ref{eq:NCRes.Weyls-law}) is equivalent to
 \begin{equation*}
 \lambda_j(P) \sim \bigg[\frac{1}{n} \bigg( \int_{\bS^{n-1}}\tau\big[ \rho_w(\xi)^{-\frac{n}{w}}\big]d\xi \bigg)\bigg]^{-\frac{w}{n}}\!\! j^{\frac{w}{n}} \qquad \text{as}\  j \rightarrow \infty.
\end{equation*}
\end{remark}

If $P$ is any elliptic operator in $\Psi^w(\T^n_\theta)$, $w>0$, with principal symbol $\rho_w(\xi)$, then we know that its absolute value $|P|$ is a positive selfadjoint elliptic \psido\ of order $w$ whose principal symbol is $|\rho_w(\xi)|$. Therefore, in this case Theorem~\ref{thm:NCRes.Weyls-law} delivers the following Weyl law. 

\begin{corollary}\label{cor:NCRes.Weyls-law-absolute-value}
 Let $P$ be any elliptic operator in $\Psi^w(\T^n_\theta)$, $w>0$, with principal symbol $\rho_w(\xi)$. As $\lambda \rightarrow \infty$ we have
 \begin{equation*}
 N\left(|P|;\lambda\right) \sim \frac{1}{n} \bigg( \int_{\bS^{n-1}}\tau\big[ \left|\rho_w(\xi)\right|^{-\frac{n}{w}}\big]d\xi \bigg) \lambda^{\frac{n}{w}}.
\end{equation*}
\end{corollary}

More generally, we have a Weyl law for elliptic \psidos\ that are selfadjoint with respect to the inner product defined by a smooth density $\nu$, i.e., a positive invertible element of $C^\infty(\T^n_\theta)$. This inner product is given by
\begin{equation}\label{eq:Weyl.inner-product-density}
 \acoup{u}{v}_\nu:=\tau\big[v^*\nu u\big], \qquad u,v\in L_2(\T^n_\theta). 
\end{equation}
We denote by $L_2(\T^n_\theta;\nu)$ the corresponding Hilbert space. 

As $\acoup{u}{v}_\nu=\acoup{\sqrt{\nu}u}{\sqrt{\nu}v}$ for all $u,v\in L_2(\T^n_\theta)$, the above inner product is equivalent to the original inner product~(\ref{eq:NCtori.cAtheta-innerproduct}). A unitary isomorphism from $L_2(\T^n_\theta;\nu)$ onto $L_2(\T^n_\theta)$ is then given by the left-multiplication operator $u\rightarrow \sqrt{\nu} u$.  Note that $\sqrt{\nu}\in C^\infty(\T^n_\theta)$, since $ C^\infty(\T^n_\theta)$ is closed under holomorphic functional calculus. 

Let $P\in \Psi^w(\T^n_\theta)$, $w>0$, be an elliptic \psido\ which is (formally) selfadjoint with respect to the inner product~(\ref{eq:Weyl.inner-product-density}) and whose principal symbol $\rho_w(\xi)$ is positive, in the sense that $\Sp(\rho_w(\xi))\subseteq (0,\infty)$ for all $\xi \neq 0$. Under the isomorphism $u\rightarrow \sqrt{\nu} u$ the operator $P$ corresponds to $\nu^{\frac12}P\nu^{-\frac12}$, which is an elliptic \psido\ of order~$w$ with principal symbol $\nu^{\frac12}\rho_w(\xi)\nu^{-\frac12}$. This operator is selfadjoint with respect to the original inner product~(\ref{eq:NCtori.cAtheta-innerproduct}) and has the same spectrum as $P$, and its principal symbol is selfadjoint and positive. Therefore, the spectrum of $P$ consists of real eigenvalues with finite multiplicity that are bounded from below. As above, we arrange them as a non-decreasing sequence $\lambda_0(P)\leq \lambda_1(P) \leq \cdots$, where each eigenvalue is repeated according to multiplicity, and we define the counting function $N(P;\lambda)$ as in~(\ref{eq:Weyl.counting-function}). We then have the following Weyl law. 

\begin{theorem}\label{thm:Weyl.Weyls-law-density}
Let $\nu$ be a smooth density, and let $P\in \Psi^w(\T^n_\theta)$, $w>0$, be an elliptic \psido\ which is selfadjoint with respect to the inner product~(\ref{eq:Weyl.inner-product-density}) and whose principal symbol $\rho_w(\xi)$ is positive. Then, as $\lambda \rightarrow \infty$, we have
 \begin{equation} \label{eq:Weyl.Weyls-law-density}
 N(P;\lambda) \sim \frac{1}{n} \bigg( \int_{\bS^{n-1}}\tau\big[ \rho_w(\xi)^{-\frac{n}{w}}\big]d\xi \bigg) \lambda^{\frac{n}{w}}.   
\end{equation}
\end{theorem}
\begin{proof}
 As $\lambda_j(P)=\lambda_j(\nu^{\frac12}P\nu^{-\frac12})$ for all $j\geq 0$, we have 
 \begin{equation*}
 N(P;\lambda)=N\big(\nu^{\frac12}P\nu^{-\frac12};\lambda\big) \qquad \text{for all $\lambda \in \R$}. 
\end{equation*}
Therefore, by applying the Weyl law~(\ref{eq:NCRes.Weyls-law}) for $\nu^{\frac12}P\nu^{-\frac12}$ we get
\begin{equation*}
 N(P;\lambda)=N\big(\nu^{\frac12}P\nu^{-\frac12};\lambda\big) \sim \frac{1}{n} \bigg( \int_{\bS^{n-1}}\tau\Big[ \big(\nu^{\frac12}\rho_w(\xi)\nu^{-\frac12}\big)^{-\frac{n}{w}}\Big]d\xi \bigg) \lambda^{\frac{n}{w}}. 
\end{equation*}
As $ \tau[(\nu^{\frac12}\rho_w(\xi)\nu^{-\frac12})^{-\frac{n}{w}}] = \tau[\nu^{\frac12}(\rho_w(\xi)^{-\frac{n}{w}})\nu^{-\frac12}]=\tau[ \rho_w(\xi)^{-\frac{n}{w}}]$,
we get the Weyl law~(\ref{eq:Weyl.Weyls-law-density}). The proof is complete. 
\end{proof}

\subsection{Weyl laws for positive/negative eigenvalues}\label{subsec:Weyl.positive-negative}
We now drop the positivity assumption on the principal symbol. Throughout this subsection we let $P\in \Psi^w(\T^n_\theta)$, $w>0$, be an elliptic \psido\ with principal symbol $\rho_w(\xi)$ which is (formally) selfadjoint with respect to the inner product~(\ref{eq:Weyl.inner-product-density}) associated with a smooth density $\nu$. As above, $\nu^{\frac12}P\nu^{-\frac12}$ is an elliptic \psido\ of order~$w$ which is selfadjoint with respect to the original inner product~(\ref{eq:NCtori.cAtheta-innerproduct}) and has the same spectrum as $P$. Its principal symbol $\nu^{\frac12}\rho_w(\xi)\nu^{-\frac12}$ is selfadjoint and invertible for all $\xi \neq 0$. In particular, the spectrum of $P$ is real, and so by Proposition~\ref{prop:Spectral.spectrum-P} it consists of isolated real eigenvalues with finite multiplicity. 

We denote by $\lambda_j^+(P)$, $j\geq 0$, the positive eigenvalues of $P$ and by $-\lambda_j^-(P)$, $j\geq 0$, its negative eigenvalues, where the sequences $(\lambda^+_j(P))_{j\geq 0}$ and $(\lambda^-_j(P))_{j\geq 0}$ are arranged as non-decreasing sequences, 
\begin{equation*}
 0<\lambda_0^\pm(P) \leq \lambda_1^\pm(P) \leq  \lambda_2^\pm(P)\leq \cdots, 
\end{equation*}
and each eigenvalue is repeated according to multiplicity. These sequences may be finite or infinite, but at least one of them is infinite. We define the \emph{counting functions} of the positive/negative eigenvalues of $P$ by 
\begin{equation*}
 N^\pm(P;\lambda):= \#\left\{j; \ \lambda_j^\pm(P)< \lambda\right\}, \qquad \lambda\geq 0. 
\end{equation*}

In what follows, given any selfadjoint invertible element $a\in C^\infty(\T^n_\theta)$, we denote by $\Pi_+(a)$ (resp., $\Pi_-(a)$) the spectral projection of $a$ associated with the positive (resp., negative) part of its spectrum, i.e., $\Pi_\pm(a)=\frac12(1\pm a|a|^{-1})$. This is an element of $C^\infty(\T^n_\theta)$, since $C^\infty(\T^n_\theta)$ is closed under holomorphic functional calculus. We also denote by $a_\pm:=\frac12(|a|\pm a)$ the positive and negative parts of $a$. As $\Pi_\pm(a^{-1})=\Pi_\pm(a)$, we have $(a^{-1})_\pm=\Pi_\pm(a)|a|^{-1}$, and hence 
\begin{equation*}
 \big(a^{-1}\big)_\pm^{s}=\Pi_\pm(a)|a|^{-s} \qquad \text{for all $s>0$}. 
\end{equation*}
We then have the following Weyl laws. 

\begin{theorem}\label{thm:NCRes.positive-and-negative-Weyls-law}
Let $\nu$ be a smooth density, and let $P\in \Psi^w(\T^n_\theta)$, $w>0$, be an elliptic \psido\ with principal symbol $\rho_w(\xi)$ which is selfadjoint with respect to the inner product~(\ref{eq:Weyl.inner-product-density}). Then we have 
\begin{equation} \label{eq:NCRes.positive-and-negative-Weyls-law}
 \lim_{\lambda \rightarrow \infty} \lambda^{-\frac{n}{w}}N^\pm(P;\lambda) = \frac{1}{n} \int_{\bS^{n-1}}\tau\Big[\big(\nu^{\frac12}\rho_w(\xi)^{-1}\nu^{-\frac12}\big)_\pm^{\frac{n}{w}}\Big]d\xi . 
\end{equation}
\end{theorem}
\begin{proof}
Upon replacing $P$ by $\nu^{\frac12}P\nu^{-\frac12}$ we may assume that $\nu=1$, which we do from now on. Thus, $P$ is selfadjoint, and $\rho_w(\xi)$ is selfadjoint and invertible for all $\xi \neq 0$. 

By Corollary~\ref{cor:powers.absolute-value} the partial inverse $|P|^{-1}$ is an operator in $\Psi^{-w}(\T^n_\theta)$ with principal symbol $|\rho_w(\xi)|^{-1}$. Therefore, by Proposition~\ref{prop:PsiDOs.composition} the sign operator $F:=P|P|^{-1}$ is an operator in $\Psi^0(\T^n_\theta)$ with principal symbol $\rho_w(\xi)|\rho_w(\xi)|^{-1}$. Let $\Pi_\pm(P)$ be the orthogonal projection onto the closed span of the eigenvectors of $P$ associated with positive/negative eigenvalues. We have 
\begin{equation*}
 \Pi_{\pm}(P) =\frac12\big(1\pm F\big)-\frac12 \Pi_0(P), 
\end{equation*}
where $\Pi_0(P)$ is the orthogonal projection onto $\ker P$, which is a smoothing operator. Thus, $ \Pi_{\pm}(P)$ is an operator in $\Psi^0(\T^n_\theta)$ whose principal symbol is equal to 
\begin{equation*}
 \frac12\left(1\pm \rho_w(\xi)|\rho_w(\xi)|^{-1}\right)=\Pi_{\pm}\big(\rho_w(\xi)\big). 
\end{equation*}

Let $\Re z>nw^{-1}$. The operator $\Pi_{\pm}(P)|P|^{-z}$ is trace-class and its non-zero eigenvalues are the numbers $\lambda_j^\pm(P)^{-z}$, $j\geq 0$. Thus, 
\begin{equation*}
\zeta\big(|P|,\Pi_{\pm}(P);z\big)= \Tr\big[ \Pi_{\pm}(P)|P|^{-z}\big] = \sum_{j\geq 0} \lambda_j^\pm(P)^{-z}= \int_0^\infty \lambda^{-z} dN^\pm(P;\lambda). 
\end{equation*}
By Proposition~\ref{prop:bg.zeta} the generalized zeta function $\zeta(|P|,\Pi_{\pm}(P);z)$ has a meromorphic extension to $\C$ with at worst simple pole singularities. Its first pole occurs at $z=nw^{-1}$, and we have
\begin{equation*}
 \Res_{z=nw^{-1}} \zeta\big(|P|,\Pi_{\pm}(P);z\big)=w^{-1}\Res\big[\Pi_{\pm}(P)|P|^{-\frac{n}{w}}\big]. 
\end{equation*}
Here $\Pi_{\pm}(P)|P|^{-n/w}$ is a \psido\ of order~$-n$ whose principal symbol is $\Pi_{\pm}(\rho_w(\xi))|\rho_w(\xi)|^{-n/w}=(\rho_w(\xi)^{-1})_\pm^{n/w}$. Thus, by~(\ref{eq:NCresidue.NCresidue-definition}) we have 
\begin{equation*}
 \Res\big[\Pi_{\pm}(P)|P|^{-\frac{n}{w}}\big] =nc_\pm, \qquad \text{where}\ c_\pm:=\frac{1}{n} \int_{\bS^{n-1}}\tau\Big[\big(\rho_w(\xi)^{-1}\big)_\pm^{\frac{n}{w}}\Big]d\xi. 
\end{equation*}
It follows that the holomorphic function,
\begin{equation*}
 \int_0^\infty \lambda^{-z} dN^\pm(P;\lambda)- \frac{nw^{-1}c_\pm}{z-nw^{-1}}, \qquad \Re z>nw^{-1}, 
\end{equation*}
 has a unique continuous extension to the closed half-plane $\{\Re z\geq nw^{-1}\}$. 

Therefore, by the Wiener--Ikehara Tauberian theorem (see, e.g.,~\cite[Chapter~III, Thm.~4.1]{Ko:Springer04}) we have
\begin{equation*}
 \lim_{\lambda \rightarrow \infty} \lambda^{-\frac{n}{w}}N^\pm(P;\lambda) = c_\pm. 
\end{equation*}
This gives the Weyl laws~(\ref{eq:NCRes.positive-and-negative-Weyls-law}). The proof is complete.
\end{proof}

\begin{remark}
 If the right-hand side of~(\ref{eq:NCRes.positive-and-negative-Weyls-law}) is positive, then the Weyl law~(\ref{eq:NCRes.positive-and-negative-Weyls-law}) is equivalent to the eigenvalue asymptotics, 
\begin{equation*}
 \lambda_j^\pm(P)\sim \bigg[ \frac{1}{n} \int_{\bS^{n-1}}\tau\Big[\big(\nu^{\frac12}\rho_w(\xi)^{-1}\nu^{-\frac12}\big)_\pm^{\frac{n}{w}}\Big]d\xi\bigg]^{-\frac{w}{n}}\! j^{\frac{w}{n}} \qquad \text{as}\  j \rightarrow \infty.
\end{equation*}
\end{remark}

\begin{remark}
 If the principal symbol $\rho_w(\xi)$ is positive, then 
 \begin{equation*}
 \big(\nu^{\frac12}\rho_w(\xi)^{-1}\nu^{-\frac12}\big)_-^{\frac{n}{w}}=0 \qquad \text{and} \qquad \big(\nu^{\frac12}\rho_w(\xi)^{-1}\nu^{-\frac12}\big)_+^{\frac{n}{w}}=\nu^{\frac12}\rho_w(\xi)^{-\frac{n}{w}}\nu^{-\frac12}. 
\end{equation*}
In this case $P$ has only finitely many negative eigenvalues. Moreover, as $\tau[\nu^{\frac12}\rho_w(\xi)^{-n/w}\nu^{-\frac12}]$ is equal to $\tau[\rho_w(\xi)^{-n/w}]$, the Weyl law for $N^+(P;\lambda)$ is the Weyl law~(\ref{eq:Weyl.Weyls-law-density}). 
\end{remark}

\section{Local and Microlocal Weyl Laws for Curved NC Tori} \label{sec:Curved}
In this section, we specialize the Weyl laws of the previous section to the geometric setting of curved NC tori. After recalling Riemannian metrics on $\T^n_\theta$ and their Laplace--Beltrami operators, we recall the spectral volume of a metric, which coincides with the Riemannian volume for self-compatible metrics, and we show that it governs the leading spectral asymptotics. We then establish microlocal and local Weyl laws for the Laplace--Beltrami operator. Finally, we use the microlocal Weyl laws to introduce a notion of quantum ergodicity for the Laplace--Beltrami operator, and we show that the flat Laplacian is not quantum ergodic. 

\subsection{Riemannian metrics on NC tori}\label{subsec:Curved.metrics}
We briefly recall the notion of Riemannian metric on $\T^n_\theta$ and its Laplace--Beltrami operator. We refer to~\cite{HP:JGP20, Ro:SIGMA13} for more detailed accounts.

By a \emph{Riemannian metric} on $\T^n_\theta$ we shall mean a matrix $g=(g_{ij})_{1\leq i,j\leq n}$ with entries $g_{ij}\in C^\infty(\T^n_\theta)$ such that $g_{ij}=g_{ji}$ is selfadjoint for all $i,j$ and $g$ is a positive invertible element of $M_n(C^\infty(\T^n_\theta))$, i.e., $g\in \GL_n^+(C^\infty(\T^n_\theta))$. This is the notion of Riemannian metric of~\cite{HP:JGP20}. A slightly weaker notion was introduced earlier by Rosenberg~\cite{Ro:SIGMA13}. We denote by $g^{-1}=(g^{ij})$ the inverse of $g$ and set 
\begin{equation}\label{eq:Curved.xi-g}
 |\xi|_g:= \biggl( \sum_{1\leq i,j\leq n} g^{ij}\xi_i\xi_j \biggr)^{\frac12}, \qquad \xi\in \R^n. 
\end{equation}
For every $\xi\neq 0$ this is a positive invertible element of $C^\infty(\T^n_\theta)$. We say that $g$ is \emph{self-compatible} when its entries $g_{ij}$ pairwise commute (see~\cite[Def.~4.11]{HP:JGP20}). 

Recall that by a \emph{smooth density} on $\T_\theta^n$ we mean a positive invertible element of $C^\infty(\T^n_\theta)$ (see~\cite{HP:JGP20}). Any smooth density $\nu$ on $\T^n_\theta$ defines the inner product~(\ref{eq:Weyl.inner-product-density}) on $L_2(\T^n_\theta)$, and we denote by $L_2(\T^n_\theta;\nu)$ the corresponding Hilbert space. 

Following~\cite{HP:JGP20, Ro:SIGMA13}, the metric $g$ gives rise to a \emph{Riemannian density}, 
\begin{equation}\label{eq:Curved.Riemannian-density}
 \nu(g):= \sqrt{\det(g)}, \qquad \text{where}\ \det(g):=\exp\big[\Tr\left(\log (g)\right)\big]. 
\end{equation}
Here $\log(g)\in M_n(C^\infty(\T^n_\theta))$ is defined by holomorphic functional calculus and $\Tr:M_n(C^\infty(\T^n_\theta))\rightarrow C^\infty(\T^n_\theta)$ is the matrix trace. As $\det(g)$ is a positive invertible element of $C^\infty(\T^n_\theta)$, so is $\nu(g)$. That is, $\nu(g)$ is a smooth density. 

The \emph{Laplace--Beltrami operator} $\Delta_{g,\nu}:C^\infty(\T^n_\theta)\rightarrow C^\infty(\T^n_\theta)$ associated with a Riemannian metric $g$ and a smooth density $\nu$ is defined by
\begin{equation*}
 \Delta_{g,\nu}u= \nu^{-1}\sum_{1\leq i,j\leq n} \delta_j\big(\sqrt{\nu}\,g^{ij}\sqrt{\nu}\, \delta_i(u)\big), \qquad u \in C^\infty(\T^n_\theta). 
\end{equation*}
For $\nu=\nu(g)$ this operator is simply denoted $\Delta_g$. The operator $\Delta_{g,\nu}$ is a second order elliptic differential operator with symbol $\rho_2(\xi)+\rho_1(\xi)$, where 
\begin{equation*}
 \rho_2(\xi)= \nu^{-\frac12} |\xi|_g^2  \nu^{\frac12}, \qquad \rho_1(\xi)= \nu^{-1} \sum_{1\leq i,j\leq n} \delta_i\big(\sqrt{\nu}\,g^{ij}\sqrt{\nu}\big)\xi_j. 
\end{equation*}
As $\Sp(\rho_2(\xi))=\Sp(|\xi|_g^2)\subseteq (0,\infty)$ for $\xi\neq 0$, we have $\Theta(\Delta_{g,\nu})=\C\setminus[0,\infty)$. With domain $W_2^2(\T^n_\theta)$, the operator $\Delta_{g,\nu}$ is selfadjoint on $L_2(\T^n_\theta;\nu)$ and has non-negative spectrum with $\ker\Delta_{g,\nu}=\C$ (see~\cite{HP:JGP20}). Hence $\check{\Theta}(\Delta_{g,\nu})=\C\setminus[0,\infty)$. 
Its complex powers $\Delta_{g,\nu}^z$, $z\in\C$, defined by the Borel functional calculus on $L_2(\T^n_\theta;\nu)$, agree with the powers $(\Delta_{g,\nu})_\phi^z$, $\phi\in(0,2\pi)$. Theorem~\ref{thm:powers.complex-powers} thus yields the following result.

\begin{proposition}[compare~{\cite[Lem.~10.3]{Po:JMP20}}]\label{prop:Curved.Laplace-Beltrami1}
 The complex powers $\Delta_{g,\nu}^z$, $z\in \C$, form a holomorphic family in $\Psi^{\bt}(\T^n_\theta)$ of order $2z$. For every $z\in \C$, the principal symbol of $\Delta_{g,\nu}^z$ is $\nu^{-\frac12}|\xi|_{g}^{2z} \nu^{\frac12}$. 
\end{proposition}

\begin{example}
If $g$ is the flat metric $g_{ij}=\delta_{ij}$, then $\nu(g)=1$ and $\Delta_{g}=\Delta$ is the flat Laplacian $\Delta=\delta_1^2+\cdots +\delta_n^2$. 
\end{example}

\begin{example}
Suppose $g$ is conformally flat, i.e., $g_{ij}=k^2\delta_{ij}$ with $k\in C^\infty(\T^n_\theta)$ positive invertible, as considered by Connes--Tretkoff~\cite{CT:Baltimore11}, Connes--Moscovici~\cite{CM:JAMS14}, and various other authors (see, e.g., \cite{FK:JNCG12, FK:JNCG15, FGK:JNCG19, LM:GAFA16, Liu:arXiv18a, Liu:arXiv18b}). Then $g$ is self-compatible, $\nu(g)=k^n$, and 
\begin{equation*}
 \Delta_g=k^{-2} \Delta + \sum_{1\leq i \leq n} k^{-n}  \delta_i(k^{n-2}) \delta_i. 
\end{equation*}
In particular, for $n=2$ we get $\Delta_g=k^{-2}\Delta$. 
\end{example}

Throughout the remainder of this section, we let $g=(g_{ij})$ be a Riemannian metric on $\T^n_\theta$, and we study the spectral asymptotics of its Laplace--Beltrami operator $\Delta_g=\Delta_{g,\nu(g)}$. We denote by $\acoup{\cdot}{\cdot}_{\nu(g)}$ the inner product~(\ref{eq:Weyl.inner-product-density}) associated with the Riemannian density $\nu(g)$. That is, 
\begin{equation}\label{eq:Curved.metric-inner-product}
 \acoup{u}{v}_{\nu(g)}= \tau\big[ v^*\nu(g)u\big], \qquad u,v\in L_2(\T^n_\theta). 
\end{equation}
As mentioned above, the operator $\Delta_g$ is selfadjoint with respect to this inner product. 

\subsection{Spectral volume and Weyl law}\label{subsec:Curved.spectral-volume}
The \emph{Riemannian volume} of $\T^n_\theta$ with respect to $g$ is defined by
\begin{equation*}
 \Vol_g(\T^n_\theta):= (2\pi)^n\tau\big[ \nu(g)\big]. 
\end{equation*}
The coefficient $(2\pi)^n$ is a normalization that ensures that for $\theta=0$ and $g_{ij}=\delta_{ij}$ we recover the volume of the ordinary torus $(\R/2\pi \Z)^n$. 

\begin{example}
 Suppose that $g$ is self-compatible (e.g., $g$ is a conformal deformation of the flat metric). Then the entries $g_{ij}$ generate a commutative $C^*$-subalgebra of $C(\T^n_\theta)$, and the determinant $\det(g)=\exp[\Tr(\log g)]$ of~(\ref{eq:Curved.Riemannian-density}) coincides with the ordinary determinant computed in the commutative ring  generated by the entries of $g$ (see~\cite[Cor.~6.6]{HP:JGP20}). Thus, in this case $\nu(g)=\sqrt{\det(g)}$ is the usual square root of that determinant.
\end{example}

\begin{example}
 If $g_{ij}=k^2\delta_{ij}$, $k\in C^\infty(\T_\theta^n)$, $k>0$, is a conformal deformation of the flat metric, then $\det(g)=k^{2n}$, and so we have
 \begin{equation*}
 \nu(g)=k^n \qquad \text{and} \qquad \Vol_g(\T^n_\theta)= (2\pi)^n\tau\left[k^{n}\right]. 
\end{equation*}
\end{example}

As we shall see, unlike in the commutative case, what comes up in the setting of Weyl laws is not the Riemannian density and the Riemannian volume as defined above.  

In what follows we let $\hat{d}\xi:=|\bS^{n-1}|^{-1}d\xi$ be the normalized surface measure of $\bS^{n-1}$. 

\begin{definition}\label{def:Curved.spectral-density}
 The \emph{Weyl density} of $g$ is 
 \begin{equation}\label{eq:Curved.spectral-density}
 \tilde{\nu}(g) := \int_{\bS^{n-1}} |\xi|_g^{-n} \hat{d}\xi , 
\end{equation}
where $|\xi|_g$ is defined as in~(\ref{eq:Curved.xi-g}).
The \emph{spectral volume} of $\T^n_\theta$ with respect to $g$ is  
\begin{equation*}
 \tVol_g(\T^n_\theta):= (2\pi)^n\tau\big[ \tilde{\nu}(g)\big]= (2\pi)^n\int_{\bS^{n-1}} \tau\big[ |\xi|_g^{-n}\big] \hat{d}\xi . 
\end{equation*}
\end{definition}

The Weyl density was introduced in~\cite[Def.~10.1]{Po:JMP20} under the name of \emph{spectral Riemannian density} (see also~\cite{SZ:SPMJ24}). The spectral volume agrees with the $n$-dimensional spectral volume of~\cite[Def.~10.3]{Po:JMP20}. The spectral volume and the Weyl density give the leading coefficients in the Weyl law for $\Delta_g$ and in its local version (see Theorem~\ref{thm:Curved.Weyl} and Corollary~\ref{cor:Curved.local-Weyl}). 

We now compare them to the original Riemannian density and Riemannian volume. If $g\in \GL_n^+(\R)$, then $\int_{\bS^{n-1}} |\xi|_g^{-n} \hat{d}\xi =\sqrt{\det(g)}$ (see~\cite[Eq.~(10.1)]{Po:JMP20}). More generally, we have the following result.

\begin{proposition}[{\cite[Prop.~10.1]{Po:JMP20}}]\label{prop:Curved.spectral-density}
 Let $g$ be a Riemannian metric on $\T^n_\theta$.
 \begin{enumerate}
  \item We have
  \begin{equation}\label{eq:Curved.alt-def}
   \tilde{\nu}(g)= \pi^{-\frac{n}2} \int_{\R^n} e^{-|\xi|^2_g}d\xi .
  \end{equation}
  \item Let $k$ be a positive invertible element of $C^\infty(\T^n_\theta)$ that commutes with every entry of $g$. Then $\tilde{\nu}(k^2g)=k^n \tilde{\nu}(g)$.
  \item If $g$ is self-compatible, then $\tilde{\nu}(g)=\nu(g)$.
 \end{enumerate}
\end{proposition}

The definition~(\ref{eq:Curved.spectral-density}) of $\tilde{\nu}(g)$ and the formula~(\ref{eq:Curved.alt-def}) make sense for matrices of any size. Namely, if $g\in \GL_{m}^+(C^\infty(\T^n_\theta))$, $m\geq 2$, then we set
\begin{equation*}
 \tilde{\nu}(g):= \int_{\bS^{m-1}} |\xi|_g^{-m} \hat{d}\xi = \pi^{-\frac{m}2} \int_{\R^m} e^{-|\xi|^2_g}d\xi, \qquad \text{where}\ |\xi|_g^2:=\sum_{1\leq i,j\leq m} g^{ij}\xi_i\xi_j, \quad \xi\in \R^m. 
\end{equation*}
Here $\hat{d}\xi$ is the normalized surface measure of $\bS^{m-1}$. 

Following~\cite[Def.~4.7]{HP:JGP20}, we say that two matrices $g'\in M_{n'}(C^\infty(\T^n_\theta))$ and $g''\in M_{n''}(C^\infty(\T^n_\theta))$ are \emph{compatible} when every entry of $g'$ commutes with every entry of $g''$. 

\begin{proposition}\label{prop:Curved.product}
 Let $g$ be a block-diagonal metric of the form, 
\begin{equation*}
 g = 
\begin{pmatrix}
 g' & 0\\
 0 & g''
\end{pmatrix}, \qquad g'\in \GL_{n'}^+(C^\infty(\T^n_\theta)), \  g''\in \GL_{n''}^+(C^\infty(\T^n_\theta)), 
\end{equation*}
with $n'+n''=n$ and $n',n''\geq 2$. Assume further that $g'$ and $g''$ are compatible. Then $\tilde{\nu}(g)=\tilde{\nu}(g')\tilde{\nu}(g'')$. 
\end{proposition}
\begin{proof}
 Given any $\xi=(\xi_1,\ldots, \xi_n)$, set $\xi'=(\xi_1,\ldots, \xi_{n'})$ and $\xi''= (\xi_{n'+1},\ldots, \xi_{n})$. As $g^{-1} $ is a block-diagonal matrix with the inverses of $g'$ and $g''$ as diagonal blocks, we have
\begin{equation*}
 |\xi|^{2}_g= \sum_{1\leq i,j\leq n} g^{ij}\xi_i\xi_j = \sum_{1\leq i,j\leq n'} g^{ij}\xi_i\xi_j + \sum_{n'+1\leq i,j\leq n} g^{ij}\xi_i\xi_j = |\xi'|_{g'}^2 + |\xi''|_{g''}^2. 
\end{equation*}

As $g'$ and $g''$ are compatible, their inverses $(g')^{-1}$ and $(g'')^{-1}$ are compatible as well (see~\cite[Lem.~4.8]{HP:JGP20}). It follows that $ |\xi'|_{g'}^2$ and $|\xi''|_{g''}^2$ commute with each other, and so $\exp(- |\xi|^{2}_g)=\exp\big(-|\xi'|_{g'}^2 - |\xi''|_{g''}^2\big)=  \exp\big(-|\xi'|_{g'}^2\big)\exp\big(-|\xi''|_{g''}^2\big)$. Thus, 
\begin{equation*}
 \int_{\R^n} e^{-|\xi|^2_g}d\xi= \int_{\R^{n'}}  \int_{\R^{n''}} e^{-|\xi'|^2_{g'}}e^{-|\xi''|^2_{g''}}d\xi'd\xi''= \int_{\R^{n'}}  e^{-|\xi'|^2_{g'}} d\xi' \int_{\R^{n''}}  e^{-|\xi''|^2_{g''}}d\xi''. 
\end{equation*}
As $\pi^{-\frac{n}{2}}=\pi^{-\frac{n'}{2}}\pi^{-\frac{n''}{2}}$, combining this with the formula~(\ref{eq:Curved.alt-def}) for $g$, $g'$ and $g''$ gives the result. 
\end{proof}

\begin{remark}\label{rmk:Curved.product-Riemannian-density}
 If $g'$ and $g''$ are compatible, then the Riemannian density satisfies the same product formula, i.e., $\nu(g)=\nu(g')\nu(g'')$ (see~\cite[Prop.~7.5]{HP:JGP20}). 
\end{remark}

As $\Delta_g$ has non-negative spectrum and $\ker \Delta_g=\C$, its eigenvalue sequence takes the form, 
\begin{equation*}
 0=\lambda_0(\Delta_g) <\lambda_1(\Delta_g) \leq \lambda_2(\Delta_g) \leq \lambda_3(\Delta_g) \leq \cdots, 
\end{equation*}
where each eigenvalue is repeated according to multiplicity. Specializing Theorem~\ref{thm:Weyl.Weyls-law-density} to $P=\Delta_g$ yields the following result. 

\begin{theorem}[Weyl Law]\label{thm:Curved.Weyl} 
Let $g$ be a Riemannian metric on $\T^n_\theta$. Then, as $\lambda \rightarrow \infty$, we have 
\begin{equation}\label{eq:Curved.Weyl}
N(\Delta_g;\lambda) \sim c(n) \tVol_g(\T^n_\theta)\lambda^{\frac{n}{2}},  \qquad c(n):=(2\pi)^{-n}|\mathbb{B}^n|. 
\end{equation}
In particular, if $g$ is a self-compatible Riemannian metric, then 
 \begin{equation}\label{eq:Curved.Weyl-self-compatible}
N(\Delta_g;\lambda) \sim c(n) \Vol_g(\T^n_\theta)\lambda^{\frac{n}{2}}.
\end{equation}
\end{theorem}
\begin{proof}
Recall that $\Delta_g$ is a second order elliptic differential operator with principal symbol $\rho_2(\xi)=\nu(g)^{-\frac12}|\xi|_g^2\nu(g)^{\frac12}$, and it is selfadjoint on $L_2(\T^n_\theta;\nu(g))$. Moreover, as $\Sp(\rho_2(\xi))=\Sp(|\xi|_g^2)\subseteq (0,\infty)$ for all $\xi\neq 0$, the principal symbol $\rho_2(\xi)$ is positive. Therefore, the operator $\Delta_g$ satisfies the assumptions of Theorem~\ref{thm:Weyl.Weyls-law-density} with $\nu=\nu(g)$ and $w=2$. In addition, as $\rho_2(\xi)^{-\frac{n}2}=\nu(g)^{-\frac12}|\xi|_g^{-n}\nu(g)^{\frac12}$, we have
\begin{equation*}
\frac{1}{n}\int_{\bS^{n-1}} \tau\big[\rho_2(\xi)^{-\frac{n}{2}}\big]d\xi =  \frac1n \int_{\bS^{n-1}} \tau\big[|\xi|_g^{-n}\big]d\xi =  \frac1n |\bS^{n-1}| \tau\left[\tilde{\nu}(g)\right]=c(n)\tVol_g(\T^n_\theta), 
 \end{equation*}
where we have set $c(n):=\frac1n (2\pi)^{-n}|\bS^{n-1}|=(2\pi)^{-n}|\bB^{n}|$. Applying~(\ref{eq:Weyl.Weyls-law-density}) to $\Delta_g$ then gives the Weyl law~(\ref{eq:Curved.Weyl}). If $g$ is self-compatible, then by Proposition~\ref{prop:Curved.spectral-density} we have $\tVol_g(\T^n_\theta)=\Vol_g(\T^n_\theta)$, and so we get~(\ref{eq:Curved.Weyl-self-compatible}). The proof is complete. 
\end{proof}

\subsection{Local and microlocal Weyl laws} \label{subsec:Curved.Weyl}
We shall now prove local and microlocal refinements of the Weyl law~(\ref{eq:Curved.Weyl}). In what follows, we let $(e_\ell)_{\ell\geq 0}$ be an orthonormal eigenbasis of $L_2(\T^n_\theta;\nu(g))$ such that
\begin{equation*}
e_\ell\in C^\infty(\T^n_\theta) \qquad \text{and} \qquad \Delta_g e_\ell = \lambda_\ell(\Delta_g) e_\ell \qquad \text{for all $\ell \geq 0$}. 
\end{equation*}
Note that as each eigenvector $e_\ell$ has unit length we have
\begin{equation*}
 \acoup{e_\ell}{e_\ell}_{\nu(g)}=\tau\big[e_\ell^*\nu(g)e_\ell\big] =\tau\big[|e_\ell|^2\nu(g)\big]=1. 
\end{equation*}
Here and throughout this section we set $|e_\ell|^2:=e_\ell e_\ell^*$. 

\begin{theorem}[Microlocal Weyl Law]\label{thm:Curved.microlocal-Weyl} For any $A\in \Psi^0(\T^n_\theta)$ with principal symbol $\rho_0(\xi)$, we have
\begin{equation}\label{eq:Curved.microlocal-Weyl}
\lim_{\lambda \rightarrow \infty} \lambda^{-\frac{n}2} \!\!\!\sum_{\lambda_\ell(\Delta_g)< \lambda} \acoup{Ae_\ell}{e_\ell}_{\nu(g)} = 
\frac{1}{n}\int_{\bS^{n-1}}\tau \big[\rho_0(\xi)\nu(g)^{-\frac12}|\xi|^{-n}_g\nu(g)^{\frac12}\big] {d}\xi .   
\end{equation}
\end{theorem}
\begin{proof}
We observe that as $\Delta_g^{-\frac{n}2}$ is a \psido\ of order~$-n$ with principal symbol $\nu(g)^{-\frac12}|\xi|_g^{-n}\nu(g)^{\frac12}$ (\cf\ Proposition~\ref{prop:Curved.Laplace-Beltrami1}), it follows from Proposition~\ref{prop:PsiDOs.composition} that $A\Delta_g^{-\frac{n}2}$ is a \psido\ of order $-n$ with principal symbol $\rho_0(\xi)\nu(g)^{-\frac12}|\xi|^{-n}_g\nu(g)^{\frac12}$. Thus, by~(\ref{eq:NCresidue.NCresidue-definition}) we have 
\begin{align*}
 \Res\big[ A\Delta_g^{-\frac{n}2}\big] & = \int_{\bS^{n-1}} \tau\big[ \rho_0(\xi)\nu(g)^{-\frac12}|\xi|^{-n}_g\nu(g)^{\frac12}\big]d\xi. 
\end{align*}
Therefore, in order to prove~(\ref{eq:Curved.microlocal-Weyl}) it is enough to show that
\begin{equation}\label{eq:Curved.microlocal-Weyl-reduced}
 \lim_{\lambda \rightarrow \infty} \lambda^{-\frac{n}2} \!\!\!\sum_{\lambda_\ell(\Delta_g)< \lambda} \acoup{Ae_\ell}{e_\ell}_{\nu(g)} = \frac{1}{n}  \Res\big[ A\Delta_g^{-\frac{n}2}\big]. 
\end{equation}
Note that both sides of the above equation are linear with respect to $A$. 

\begin{claim*}
 Any $A\in \Psi^0(\T^n_\theta)$ can be put in the form, 
\begin{equation*}
 A= A_1-A_2 +i(A_3-A_4), 
\end{equation*}
where $A_j$, $j=1,\ldots, 4$, is a zeroth order \psido\ which is a positive operator on $L_2(\T^n_\theta;\nu(g))$. 
\end{claim*}
\begin{proof}[Proof of the Claim] 
 Set $B_1=\frac{1}{2}(A+A^*)$ and $B_2=\frac{1}{2i}(A-A^*)$, where $A^*$ is the adjoint of $A$ on $L_2(\T^n_\theta;\nu(g))$. The operators $B_1$ and $B_2$ are both selfadjoint on $L_2(\T^n_\theta;\nu(g))$ and we have
\begin{equation*}
 A=B_1+iB_2 = (B_1+\|B_1\|)-\|B_1\|+ i\big[(B_2+\|B_2\|)-\|B_2\|\big]. 
\end{equation*}
Thus, $A=A_1-A_2+i(A_3-A_4)$, where we have set
\begin{equation*}
 A_1=B_1+\|B_1\| , \quad A_2= \|B_1\|, \quad  A_3=B_2+\|B_2\| , \quad A_4= \|B_2\|. 
\end{equation*}
Here $\|B_j\|$ is the norm of $B_j$ as an operator on $L_2(\T^n_\theta;\nu(g))$. The operators $A_j$, $j=1,\ldots, 4$, are positive operators on $L_2(\T^n_\theta;\nu(g))$. Therefore, in order to obtain the claim we only have to show that these operators are zeroth order \psidos. As $A$ is a zeroth order \psido, we only need to show that $A^*$ is a zeroth order \psido. 

Let $A^\dagger$ be the adjoint of $A$ with respect to the inner product $\acoup{\cdot}{\cdot}$ of $L_2(\T^n_\theta)$. This is a zeroth order \psido\ (see Proposition~\ref{prop:PsiDOs.adjoint}). Let $u,v\in C^\infty(\T^n_\theta)$. We have
\begin{equation*}
\acoup{A^*u}{v}_{\nu(g)}= \acoup{u}{Av}_{\nu(g)}= \tau\big[ (Av)^*\nu(g)u\big]= \acoup{\nu(g)u}{Av}=\acoup{A^\dagger(\nu(g)u)}{v}. 
\end{equation*}
Note that $\acoup{A^\dagger(\nu(g)u)}{v}$ is equal to
\begin{equation*}
 \tau\big[v^*A^\dagger(\nu(g)u)\big]= \tau\left[v^*\nu(g)\left(\nu(g)^{-1}A^\dagger(\nu(g)u)\right)\right] = \acoup{\nu(g)^{-1}A^\dagger(\nu(g)u)}{v} _{\nu(g)}. 
\end{equation*}
Therefore, we see that $\acoup{A^*u}{v}_{\nu(g)}=  \acoup{\nu(g)^{-1}A^\dagger(\nu(g)u)}{v} _{\nu(g)}$ for all $u,v\in C^\infty(\T^n_\theta)$. It then follows that $A^*=\nu(g)^{-1}A^\dagger\nu(g)$. Recall that $\Psi^0(\T^n_\theta)$ is a subalgebra of $\cL(C^\infty(\T^n_\theta))$ that contains the operators of left-multiplication by elements of $C^\infty(\T^n_\theta)$. As $A^\dagger\in  \Psi^0(\T^n_\theta)$, it then follows that $A^*=\nu(g)^{-1}A^\dagger\nu(g)$ is a zeroth order \psido\ as well. The proof of the claim is complete. 
\end{proof}

Thanks to the above claim and the linearity of both sides of~(\ref{eq:Curved.microlocal-Weyl-reduced}) with respect to $A$ we see that in order to establish~(\ref{eq:Curved.microlocal-Weyl-reduced}) it is enough to do it when $A$ is a positive operator on $L_2(\T^n_\theta;\nu(g))$. 

Let $A\in \Psi^0(\T^n_\theta)$ be positive on $L_2(\T^n_\theta;\nu(g))$. In particular, $\acoup{Ae_\ell}{e_\ell}_{\nu(g)}\geq 0$ for all $\ell\geq 0$. Set
\begin{equation} \label{eq:Curved.counting-function-with-A}
 N(\Delta_g,A;\lambda)= \sum_{\lambda_\ell(\Delta_g)< \lambda}\acoup{Ae_\ell}{e_\ell}_{\nu(g)}, \qquad \lambda\geq 0.
\end{equation}
The function $\lambda \rightarrow N(\Delta_g,A;\lambda)$ is a non-decreasing non-negative function on $[0,\infty)$. The Stieltjes measure $dN(\Delta_g,A;\lambda)$ is just $\sum_{\ell \geq 0}\acoup{Ae_\ell}{e_\ell}_{\nu(g)} \delta_{\lambda_\ell(\Delta_g)}$, where $\delta_{\lambda_\ell(\Delta_g)}$ is the Dirac mass at $\lambda_\ell(\Delta_g)$. Thus, given any non-negative function $f$ on $[0,\infty)$, we have
\begin{equation*}
 \int_0^\infty f(\lambda) dN(\Delta_g,A;\lambda)= \sum_{\ell \geq 0}\acoup{Ae_\ell}{e_\ell}_{\nu(g)} f\left(\lambda_\ell(\Delta_g)\right). 
\end{equation*}

By Proposition~\ref{prop:Curved.Laplace-Beltrami1} the operator $\Delta_g^{-s}$, $s>\frac{n}2$, is a \psido\ of order~$-2s<-n$, and hence is trace-class. Thus, $\sum_{\ell\geq 1}\lambda_\ell(\Delta_g)^{-s}=\Tr[\Delta_g^{-s}]<\infty$ for $s>\frac{n}2$. As $0\leq \acoup{Ae_\ell}{e_\ell}_{\nu(g)}\leq \|A\|$ for all $\ell\geq 0$, it follows that $\sum_{\ell\geq 1}\acoup{Ae_\ell}{e_\ell}_{\nu(g)}\lambda_\ell(\Delta_g)^{-\Re z}<\infty$ for $\Re z>\frac{n}2$. That is, the function $\lambda \rightarrow \lambda^{-z}$ is integrable near $\lambda=\infty$ with respect to $dN(\Delta_g,A;\lambda)$ for $\Re z>\frac{n}2$. Thus, given $\epsilon \in (0,\lambda_1(\Delta_g))$, we have
\begin{equation*}
 \int_\epsilon^\infty \lambda^{-z}dN(\Delta_g,A;\lambda)= \sum_{\ell \geq 1}\acoup{Ae_\ell}{e_\ell}_{\nu(g)} \lambda_\ell(\Delta_g)^{-z}, 
  \qquad \Re z>\frac{n}2. 
\end{equation*}
As $\Delta_g^{-z}e_\ell= \lambda_\ell(\Delta_g)^{-z}e_\ell$, we have $\acoup{Ae_\ell}{e_\ell}_{\nu(g)} \lambda_\ell(\Delta_g)^{-z}=  \acoup{A\Delta_g^{-z}e_\ell}{e_\ell}_{\nu(g)}$. Combining this with the fact that $(e_\ell)_{\ell \geq 0}$ is an orthonormal basis of $L_2(\T^n_\theta;\nu(g))$, we get
\begin{equation*}
  \int_\epsilon^\infty \lambda^{-z}dN(\Delta_g,A;\lambda)= \sum_{\ell \geq 1}  \acoup{A\Delta_g^{-z}e_\ell}{e_\ell}_{\nu(g)} =\Tr\big[A\Delta_g^{-z}\big]=\zeta(\Delta_g,A;z), \qquad \Re z>\frac{n}2. 
\end{equation*}
By Proposition~\ref{prop:bg.zeta} the generalized zeta function $\zeta(\Delta_g,A;z)$ has a meromorphic continuation to all of $\C$ with at worst simple poles at integers and half-integers~$\leq \frac{n}{2}$. Moreover, we have 
\begin{equation*}
 \Res_{z=\frac{n}2}  \zeta(\Delta_g,A;z) = \frac12 \Res\big[ A\Delta_g^{-\frac{n}2}\big]. 
\end{equation*}
Therefore, we are in a position to apply the Wiener--Ikehara Tauberian theorem (see, e.g.,~\cite[Chapter~III, Thm.~4.1]{Ko:Springer04}). Namely, we get
\begin{equation*}
 \lim_{\lambda \rightarrow \infty} \lambda^{-\frac{n}2} N(\Delta_g,A;\lambda)= \frac{1}{n} \Res\big[ A\Delta_g^{-\frac{n}2}\big].
\end{equation*}
This establishes~(\ref{eq:Curved.microlocal-Weyl-reduced}). The proof is complete. 
\end{proof}

\begin{corollary}[Local Weyl Law]\label{cor:Curved.local-Weyl} For all $a\in C^\infty(\T^n_\theta)$, we have 
\begin{equation}\label{eq:Curved.local-Weyl}
\lim_{\lambda \rightarrow \infty} \lambda^{-\frac{n}2} \!\!\!\sum_{\lambda_\ell(\Delta_g)< \lambda} \tau\big[ a|e_\ell|^2\nu(g)\big] = 
c(n)(2\pi)^n\tau \big[a\, \nu(g)^{-\frac12}\tilde{\nu}(g)\nu(g)^{\frac12}\big] .   
\end{equation}
In particular, if $g$ is a self-compatible Riemannian metric, then 
\begin{equation}\label{eq:Curved.local-Weyl2}
\lim_{\lambda \rightarrow \infty} \lambda^{-\frac{n}2} \!\!\!\sum_{\lambda_\ell(\Delta_g)< \lambda} \tau\big[ a|e_\ell|^2\nu(g)\big] = 
c(n)(2\pi)^n\tau \big[a\nu(g)\big] .   
\end{equation}
\end{corollary}
\begin{proof}
 Let $a\in C^\infty(\T^n_\theta)$. We regard the left-multiplication by $a$ as a zeroth order \psido\ with principal symbol $\rho_0(\xi)=a$. Note also that $\acoup{ae_\ell}{e_\ell}_{\nu(g)} =\tau[e_\ell^*\nu(g) ae_\ell]= \tau[ a|e_\ell|^2\nu(g)]$. Therefore, Theorem~\ref{thm:Curved.microlocal-Weyl} gives
\begin{equation*}
  \lim_{\lambda \rightarrow \infty} \lambda^{-\frac{n}2} \!\!\!\sum_{\lambda_\ell(\Delta_g)< \lambda} \tau\big[ a|e_\ell|^2\nu(g)\big] = 
   \frac{1}{n} \int_{\bS^{n-1}}\tau \big[a\,\nu(g)^{-\frac12}|\xi|^{-n}_g\nu(g)^{\frac12}\big] {d}\xi = \tau\big[ a\, \nu(g)^{-\frac12}\hat{\nu}\nu(g)^{\frac12}\big],  
\end{equation*}
where 
\begin{equation*}
 \hat{\nu}= \frac{1}{n} \int_{\bS^{n-1}} |\xi|^{-n}_g d\xi = \frac{1}{n}|\bS^{n-1}| \tilde{\nu}(g)=c(n)(2\pi)^n\tilde{\nu}(g). 
\end{equation*}
This gives the asymptotics~(\ref{eq:Curved.local-Weyl}).

If the Riemannian metric $g$ is self-compatible, then Proposition~\ref{prop:Curved.spectral-density} asserts that $\tilde{\nu}(g)=\nu(g)$. Thus, in this case $\nu(g)^{-\frac12}\tilde{\nu}(g)\nu(g)^{\frac12}=\nu(g)$, and so we get~(\ref{eq:Curved.local-Weyl2}). The result is proved. 
\end{proof}

It follows from Remark~\ref{rmk:NCRes.Weyls-law-eigenvalues} that the Weyl law~(\ref{eq:Curved.Weyl}) is equivalent to 
\begin{equation} \label{eq:Curved.Weyl2}
\lambda_j\big(\Delta_g\big) \sim  \left[c(n) \tVol_g(\T^n_\theta)\right]^{-\frac{2}{n}}\! j^{\frac{2}{n}} 
   \qquad \text{as $j\rightarrow \infty$}.  
\end{equation}
Likewise, the above microlocal and local Weyl laws can be reformulated as follows. 

\begin{theorem}[Microlocal Weyl Law; Eigenvalue Version]\label{thm:Curved.microlocal-Weyl-2} 
 For any $A\in \Psi^0(\T^n_\theta)$ with principal symbol $\rho_0(\xi)$, we have
\begin{equation}\label{eq:Curved.microlocal-Weyl-2}
 \lim_{N\rightarrow \infty} \frac{1}{N} \sum_{\ell < N} \acoup{Ae_\ell}{e_\ell}_{\nu(g)} = \frac{(2\pi)^n}{\tVol_g(\T^n_\theta)} \int_{\bS^{n-1}}\tau\big[ \rho_0(\xi)\nu(g)^{-\frac12}|\xi|_g^{-n}\nu(g)^{\frac12}\big] \hat{d}\xi . 
\end{equation}
\end{theorem}
\begin{proof}
As in the proof of Theorem~\ref{thm:Curved.microlocal-Weyl} it is enough to prove the result in the case $A$ is selfadjoint and positive with respect to the inner product $\acoup{\cdot}{\cdot}_{\nu(g)}$.

Let $N(\Delta_g, A; \lambda)$ be the function given in~(\ref{eq:Curved.counting-function-with-A}) and $a>1$. Since $A$ is positive, we have
\begin{align*}
N(\Delta_g, A; \lambda_N(\Delta_g)) &\leq \sum_{\ell<N} \acoup{Ae_\ell}{e_\ell}_{\nu(g)}
\\
&\leq N(\Delta_g, A; a\lambda_N(\Delta_g)) - \acoup{Ae_N}{e_N}_{\nu(g)}
\\
&\leq N(\Delta_g, A; a\lambda_N(\Delta_g)) .
\end{align*}
Hence
\begin{align*}
\lambda_N(\Delta_g)^{-\frac{n}{2}} N(\Delta_g, A; \lambda_N(\Delta_g)) &\leq \lambda_N(\Delta_g)^{-\frac{n}{2}} \sum_{\ell<N} \acoup{Ae_\ell}{e_\ell}_{\nu(g)}\\
&\leq a^{\frac{n}{2}} \big(a\lambda_N(\Delta_g)\big)^{-\frac{n}{2}} N(\Delta_g, A; a\lambda_N(\Delta_g)) .
\end{align*}
Taking $N\rightarrow\infty$ and then $a\rightarrow 1^+$, Theorem~\ref{thm:Curved.microlocal-Weyl} gives
\begin{equation}
\lim_{N\rightarrow \infty} \lambda_N(\Delta_g)^{-\frac{n}2} \sum_{\ell < N}  \acoup{Ae_\ell}{e_\ell}_{\nu(g)} = \frac{1}{n} \int_{\bS^{n-1}}\tau\big[ \rho_0(\xi)\nu(g)^{-\frac12}|\xi|_g^{-n}\nu(g)^{\frac12}\big] {d}\xi .
\label{eq:Curved.microlocal-Weyl-2-before-introducing-Laplace-Beltrami-Weyl-law}
\end{equation}
By the Weyl law~(\ref{eq:Curved.Weyl2}) we have $\lambda_N(\Delta_g)^{-\frac{n}{2}}\sim c(n)\tVol_g(\T^n_\theta)N^{-1}$. Combining this with~(\ref{eq:Curved.microlocal-Weyl-2-before-introducing-Laplace-Beltrami-Weyl-law}) we obtain
\begin{equation*}
 \lim_{N\rightarrow \infty} \frac{1}{N} \sum_{\ell < N} \acoup{Ae_\ell}{e_\ell}_{\nu(g)} = \frac{1}{nc(n)\tVol_g(\T^n_\theta)} \int_{\bS^{n-1}}\tau\big[ \rho_0(\xi)\nu(g)^{-\frac12}|\xi|_g^{-n}\nu(g)^{\frac12}\big] {d}\xi. 
\end{equation*}
As $nc(n)=(2\pi)^{-n}n|\bB^n|=(2\pi)^{-n}|\bS^{n-1}|$ we get the asymptotics~(\ref{eq:Curved.microlocal-Weyl-2}). The proof is complete.
\end{proof}

\begin{corollary}[Local Weyl Law; Eigenvalue Version]\label{cor:Curved.local-Weyl-2}
 For all $a\in C^\infty(\T^n_\theta)$, 
\begin{equation}\label{eq:Curved.local-Weyl-2}
 \lim_{N\rightarrow \infty} \frac1N \sum_{\ell <N} \tau\big[ a|e_\ell|^2\nu(g)\big] = \frac{1}{\tVol_g(\T^n_\theta)} (2\pi)^n\tau\big[ a\,\nu(g)^{-\frac12}\tilde{\nu}(g)\nu(g)^{\frac12}\big].
\end{equation}
In particular, if the Riemannian metric $g$ is self-compatible, then
\begin{equation}\label{eq:Curved.local-Weyl-2-self-compatible}
 \lim_{N\rightarrow \infty} \frac1N \sum_{\ell <N} \tau\big[ a|e_\ell|^2\nu(g)\big] = \frac{1}{\Vol_g(\T^n_\theta)} (2\pi)^n\tau\big[ a\nu(g)\big].
\end{equation}
\end{corollary}

\begin{proof}
As in the proof of Corollary~\ref{cor:Curved.local-Weyl} we regard $a\in C^\infty(\T^n_\theta)$ as a zeroth order \psido\ with principal symbol $\rho_0(\xi) = a$. Combining the equalities given in the proof of Corollary~\ref{cor:Curved.local-Weyl},
\begin{align*}
\acoup{ae_\ell}{e_\ell}_{\nu(g)} &= \tau[ a|e_\ell|^2\nu(g)] ,
\\
\int_{\bS^{n-1}}\tau \big[a\,\nu(g)^{-\frac12}|\xi|^{-n}_g\nu(g)^{\frac12}\big] {d}\xi &= |\bS^{n-1}|\tau\big[ a\,\nu(g)^{-\frac12}\tilde{\nu}(g)\nu(g)^{\frac12}\big] ,
\end{align*}
with~(\ref{eq:Curved.microlocal-Weyl-2}) we obtain~(\ref{eq:Curved.local-Weyl-2}).

If the Riemannian metric $g$ is self-compatible, then along the same lines as in the proof of Corollary~\ref{cor:Curved.local-Weyl} we derive~(\ref{eq:Curved.local-Weyl-2-self-compatible}) from~(\ref{eq:Curved.local-Weyl-2}) by applying the equality $\nu(g)^{-\frac12}\tilde{\nu}(g)\nu(g)^{\frac12}=\nu(g)$. This completes the proof.
\end{proof}

\begin{remark}\label{rmk:Curved.spectral-Riemannian-functional}
 As left-multiplication by $a$ is not a $*$-representation on $L_2(\T^n_\theta;\nu(g))$ (its adjoint with respect to the inner product~(\ref{eq:Curved.metric-inner-product}) is the left-multiplication by $\nu(g)^{-1}a^*\nu(g)$), the functionals $a \rightarrow \acoup{ae_\ell}{e_\ell}_{\nu(g)}=\tau[a|e_\ell|^2\nu(g)]$ need not be positive when $\nu(g)$ is not central. Nonetheless~(\ref{eq:Curved.local-Weyl-2}) means that their Ces\`aro means converge weakly to the \emph{spectral Riemannian functional}, 
\begin{equation*}
 \tilde{\varphi}_g(a): =  \frac{(2\pi)^n}{\tVol_g(\T^n_\theta)} \tau\big[ a\,\nu(g)^{-\frac12}\tilde{\nu}(g)\nu(g)^{\frac12}\big] = \frac{1}{\tau[\tilde{\nu}(g)]} \tau\big[ a\,\nu(g)^{-\frac12}\tilde{\nu}(g)\nu(g)^{\frac12}\big], \qquad a \in C^\infty(\T^n_\theta), 
\end{equation*}
which satisfies $\tilde{\varphi}_g(1)=1$. 
\end{remark}

\begin{remark}\label{rmk:Curved.local-Weyl-general}
The proofs of Theorem~\ref{thm:Curved.microlocal-Weyl} and Theorem~\ref{thm:Curved.microlocal-Weyl-2} only use the fact that $\Delta_g$ is an elliptic \psido\ with positive principal symbol which is selfadjoint with respect to the inner product defined by a smooth density. Therefore, they extend to any operator $P\in \Psi^w(\T^n_\theta)$, $w>0$, satisfying the assumptions of Theorem~\ref{thm:Weyl.Weyls-law-density} (the finitely many non-positive eigenvalues of $P$ are dealt with as in the proof of Theorem~\ref{thm:NCRes.Weyls-law}). In particular, let $\nu$ be the corresponding density and $\rho_w(\xi)$ the principal symbol of $P$. In addition, let $(e_\ell)_{\ell\geq 0}$ be an orthonormal basis of $L_2(\T^n_\theta;\nu)$ such that $Pe_\ell=\lambda_\ell(P)e_\ell$ for all $\ell\geq 0$. Then, for all $a\in C^\infty(\T^n_\theta)$, we have 
\begin{equation*}
 \lim_{\lambda \rightarrow \infty} \lambda^{-\frac{n}{w}} \!\!\!\sum_{\lambda_\ell(P)< \lambda} \tau\big[ a|e_\ell|^2\nu\big] = \tau\big[a\nu_{{}_{P}}\big], 
\end{equation*}
where we have set
\begin{equation*}
 \nu_{{}_{P}}:=\frac{1}{n}\int_{\bS^{n-1}}\rho_w(\xi)^{-\frac{n}{w}}d\xi \in C^\infty(\T^n_\theta). 
\end{equation*}
For $a=1$ this is the Weyl law~(\ref{eq:Weyl.Weyls-law-density}). 
\end{remark}

\subsection{Toward quantum ergodicity}\label{subsec:Curved.QE}
For the Laplacian of a closed Riemannian manifold $(M,g)$ the microlocal Weyl law is a key ingredient in the proof of the quantum ergodicity theorem of Shnirelman~\cite{Sn:UMN74}, Zelditch~\cite{Ze:DMJ87}, and Colin de Verdi\`ere~\cite{CdV:CMP85}. Recall that a subset $S\subseteq \N_0$ has density $\delta \in [0,1]$ if 
\begin{equation*}
 \frac{1}{N+1} \#\big(S\cap\{0,\ldots,N\}\big)\longrightarrow \delta \qquad \text{as}\ N\rightarrow \infty. 
\end{equation*}
The quantum ergodicity theorem asserts that, if the geodesic flow is ergodic, then, for any orthonormal eigenbasis $(e_\ell)_{\ell\geq 0}$ of the Laplacian, there is a subset $S\subseteq \N_0$ of density one such that 
\begin{equation*}
 \lim_{\substack{\ell\rightarrow \infty\\ \ell \in S}} \acoup{Ae_\ell}{e_\ell}=\int_{S^*M}\sigma_0(A)d\mu \qquad \text{for all $A\in \Psi^0(M)$}, 
\end{equation*}
where $\sigma_0(A)$ is the principal symbol of $A$ and $\mu$ is the normalized Liouville measure of the cosphere bundle $S^*M$. In other words, the eigenfunctions $e_\ell$, $\ell\in S$, become equidistributed in phase space. The quantum unique ergodicity conjecture of Rudnick--Sarnak~\cite{RS:CMP94} further asserts that, if $(M,g)$ has negative curvature, then the above convergence holds along the full sequence, i.e., we may take $S=\N_0$. We refer to~\cite{An:AM08, Li:AM06} for important results toward this conjecture.

In this subsection we explain how the microlocal Weyl laws of the previous subsection lead to a notion of \emph{quantum ergodicity} for curved NC tori. 

Let $\omega_g:\Psi^0(\T^n_\theta)\rightarrow \C$ be the linear functional given by the right-hand side of~(\ref{eq:Curved.microlocal-Weyl-2}), i.e., 
\begin{equation*}
 \omega_g(A):= \frac{(2\pi)^n}{\tVol_g(\T^n_\theta)} \int_{\bS^{n-1}}\tau\big[ \rho_0(\xi)\nu(g)^{-\frac12}|\xi|_g^{-n}\nu(g)^{\frac12}\big] \hat{d}\xi, \qquad A\in \Psi^0(\T^n_\theta), 
\end{equation*}
where $\rho_0(\xi)$ is the principal symbol of $A$. Thus, Theorem~\ref{thm:Curved.microlocal-Weyl-2} asserts that, for any orthonormal eigenbasis $(e_\ell)_{\ell\geq 0}$ of $\Delta_g$, the Ces\`aro means of the functionals $A\rightarrow \acoup{Ae_\ell}{e_\ell}_{\nu(g)}$ converge to $\omega_g$. On a closed Riemannian manifold the corresponding functional is the integration of the principal symbol against the Liouville measure as above. 

\begin{proposition}\label{prop:Curved.omega-g}
 The following hold. 
\begin{enumerate}
 \item[(1)] $\omega_g(A)$ depends only on the principal symbol of $A$, and we have 
 \begin{equation*}
 \omega_g(A)=\frac{\Res\big[A\Delta_g^{-\frac{n}2}\big]}{\Res\big[\Delta_g^{-\frac{n}2}\big]} \qquad \text{for all $A\in \Psi^0(\T^n_\theta)$}. 
\end{equation*}

\item[(2)] $\omega_g(1)=1$, and $\omega_g(A)\geq 0$ for every $A\in \Psi^0(\T^n_\theta)$ which is a positive operator on $L_2(\T^n_\theta;\nu(g))$. 

\item[(3)] The restriction of $\omega_g$ to $C^\infty(\T^n_\theta)$ is the spectral Riemannian functional $\tilde{\varphi}_g$ of Remark~\ref{rmk:Curved.spectral-Riemannian-functional}. 
\end{enumerate}
\end{proposition}
\begin{proof}
 The first part follows from the formula for $\Res[A\Delta_g^{-\frac{n}2}]$ in the proof of Theorem~\ref{thm:Curved.microlocal-Weyl} together with the equality,
 \[ 
 \int_{\bS^{n-1}}\tau[\nu(g)^{-\frac12}|\xi|_g^{-n}\nu(g)^{\frac12}]\hat{d}\xi=\tau[\tilde{\nu}(g)]=(2\pi)^{-n}\tVol_g(\T^n_\theta).\]
 This equality also gives $\omega_g(1)=1$. If $A$ is a positive operator on $L_2(\T^n_\theta;\nu(g))$, then $\acoup{Ae_\ell}{e_\ell}_{\nu(g)}\geq 0$ for all $\ell\geq 0$, and so $\omega_g(A)\geq 0$ by Theorem~\ref{thm:Curved.microlocal-Weyl-2}. The last part follows from~(\ref{eq:Curved.local-Weyl-2}). 
\end{proof}

\begin{definition}\label{def:Curved.QE}
 We say that $\Delta_g$ is \emph{quantum ergodic} if, for every orthonormal basis $(e_\ell)_{\ell\geq 0}$ of $L_2(\T^n_\theta;\nu(g))$ such that $\Delta_ge_\ell=\lambda_\ell(\Delta_g)e_\ell$ for all $\ell\geq 0$, there is a subset $S\subseteq \N_0$ of density one such that 
\begin{equation*}
 \lim_{\substack{\ell\rightarrow \infty\\ \ell \in S}} \acoup{Ae_\ell}{e_\ell}_{\nu(g)}=\omega_g(A) \qquad \text{for all $A\in \Psi^0(\T^n_\theta)$}. 
\end{equation*}
\end{definition}

\begin{remark}
 Definition~\ref{def:Curved.QE} is the direct analogue of the usual definition of quantum ergodicity for the Laplacian of a closed Riemannian manifold (see, e.g., \cite{HM:JFA25}). In particular, as the eigenvalues of $\Delta_g$ may have multiplicity, the convergence is required for every orthonormal eigenbasis. 
\end{remark}

\begin{remark}
 An approach to quantum ergodicity in the framework of $C^*$-dynamical systems is given by Zelditch~\cite{Ze:CMP96}. In that approach the role of the Liouville measure is played by the classical limit state, i.e., the limit of the averages of the eigenstates of energy at most~$E$ as $E\rightarrow \infty$. Theorem~\ref{thm:Curved.microlocal-Weyl} shows that, for the Laplace--Beltrami operator $\Delta_g$, this state is the functional $\omega_g$ above. Note however that the main results of~\cite{Ze:CMP96} assume the classical limit to be abelian, or at least $G$-abelian, which need not be the case here. 
\end{remark}

\begin{remark}
 A notion of ergodicity of the geodesic flow of a spectral triple and its relation with quantum ergodicity are studied by Hekkelman--McDonald~\cite{HM:JFA25}. Note that, when $\nu(g)$ is not central, the left-multiplication operators do not give rise to a $*$-representation of $C^\infty(\T^n_\theta)$ on $L_2(\T^n_\theta;\nu(g))$, and so in general $\Delta_g$ is not associated with a spectral triple over $C^\infty(\T^n_\theta)$. 
\end{remark}

Let us look at the flat Laplacian $\Delta=\delta_1^2+\cdots+\delta_n^2$. This is the Laplace--Beltrami operator of the flat metric $g_{ij}=\delta_{ij}$. In this case $\nu(g)=1$ and $\omega_g(A)=\int_{\bS^{n-1}}\tau[\rho_0(\xi)]\hat{d}\xi$. Moreover, the unitaries $U^k$, $k\in \Z^n$, form an orthonormal eigenbasis, since $\Delta(U^k)=|k|^2U^k$. 

Let $a\in C^\infty(\T^n_\theta)$ and $k\in \Z^n$. As $U^k$ is a unitary, we get
\begin{equation*}
 \acoup{aU^k}{U^k}=\tau\big[aU^k(U^k)^*\big]=\tau[a]. 
\end{equation*}
As $a$ has principal symbol $\rho_0(\xi)=a$, we also have 
\begin{equation*}
 \omega_g(a)=\int_{\bS^{n-1}}\tau[a]\hat{d}\xi=\tau[a]. 
\end{equation*}
Therefore, we see that
\begin{equation*}
 \acoup{aU^k}{U^k}=\omega_g(a) \qquad \text{for all $a\in C^\infty(\T^n_\theta)$ and $k\in \Z^n$}. 
\end{equation*}
Thus, for this eigenbasis there is equidistribution at the level of the algebra $C^\infty(\T^n_\theta)$. However, this does not hold at the level of $\Psi^0(\T^n_\theta)$. 

\begin{proposition}\label{prop:Curved.flat-not-QE}
 The flat Laplacian $\Delta$ is not quantum ergodic. 
\end{proposition}
\begin{proof}
 Let $(k_\ell)_{\ell\geq 0}$ be an enumeration of $\Z^n$ such that $|k_\ell|\leq |k_{\ell+1}|$ for all $\ell\geq 0$, and set $e_\ell=U^{k_\ell}$. In particular, $k_0=0$ and $|k_\ell|\geq 1$ for all $\ell\geq 1$. Then $(e_\ell)_{\ell\geq 0}$ is an orthonormal basis of $L_2(\T^n_\theta)$ such that $\Delta e_\ell=\lambda_\ell(\Delta)e_\ell$ for all $\ell\geq 0$. 

Let $f\in C^\infty(\bS^{n-1})$ be a non-constant real-valued function, and let $\chi\in C^\infty_c(\R^n)$ be such that $\chi(\xi)=1$ near $\xi=0$ and $\chi(\xi)=0$ for $|\xi|\geq 1$. Then $\rho(\xi):=(1-\chi(\xi))f(|\xi|^{-1}\xi)$ is a symbol in $S^0(\T^n_\theta\times\R^n)$ with principal symbol $f(|\xi|^{-1}\xi)$. Let $A=P_\rho$ be the corresponding operator in $\Psi^0(\T^n_\theta)$. As $A(U^k)=\rho(k)U^k$ for all $k\in \Z^n$ and $|k_\ell|\geq 1$ for $\ell \geq 1$, we have 
\begin{equation*}
 \acoup{Ae_\ell}{e_\ell}=\rho(k_\ell)=f\big(|k_\ell|^{-1}k_\ell\big) \qquad \text{for all $\ell\geq 1$}. 
\end{equation*}
Moreover, as $A$ has principal symbol $f(|\xi|^{-1}\xi)$, we have
\begin{equation*}
 \omega_g(A)=\int_{\bS^{n-1}}f(\xi)\hat{d}\xi. 
\end{equation*}

As $f$ is continuous and non-constant, there are $\epsilon>0$ and an open ball $V\subseteq \bS^{n-1}$ such that $|f(\xi)-\omega_g(A)|\geq \epsilon$ for all $\xi\in V$. Set $T=\{\ell\geq 1;\ |k_\ell|^{-1}k_\ell\in V\}$. Let $h\in C^\infty(\bS^{n-1})$ be such that $0\leq h\leq 1$, $\op{supp}(h)\subseteq V$, and $\int_{\bS^{n-1}}h(\xi)\hat{d}\xi>0$. In addition, let $B\in \Psi^0(\T^n_\theta)$ be the \psido\ with symbol $(1-\chi(\xi))h(|\xi|^{-1}\xi)$. In the same way as above, we have 
\begin{equation*}
 \acoup{Be_\ell}{e_\ell}=h\big(|k_\ell|^{-1}k_\ell\big) \quad \text{for all $\ell\geq 1$}, \qquad \text{and} \qquad \omega_g(B)=\int_{\bS^{n-1}}h(\xi)\hat{d}\xi. 
\end{equation*}
As $0\leq h\leq 1$ and $\op{supp}(h)\subseteq V$, we have $\acoup{Be_\ell}{e_\ell}\leq 1$ if $\ell \in T$ and $\acoup{Be_\ell}{e_\ell}=0$ if $\ell \geq 1$ and $\ell\not\in T$. Thus,
\begin{equation*}
 \#\{\ell\in T;\ \ell<N\} \geq \sum_{1\leq \ell<N} \acoup{Be_\ell}{e_\ell} \qquad \text{for all $N\geq 1$}. 
\end{equation*}
Combining this with Theorem~\ref{thm:Curved.microlocal-Weyl-2} we get
\begin{equation*}
 \liminf_{N\rightarrow \infty}\frac{1}{N}\#\{\ell\in T;\ \ell<N\}\geq \lim_{N\rightarrow \infty} \frac{1}{N} \sum_{\ell<N} \acoup{Be_\ell}{e_\ell} =\omega_g(B)>0. 
\end{equation*}

Let $S\subseteq \N_0$ be a subset of density one. As $\N_0\setminus S$ has density zero, we have 
\begin{equation*}
 \#\{\ell\in T\cap S;\ \ell<N\} \geq \#\{\ell\in T;\ \ell<N\} - \#\{\ell\not\in S;\ \ell<N\}= \#\{\ell\in T;\ \ell<N\} +\op{o}(N). 
\end{equation*}
Combining this with the above inequality shows that $T\cap S$ is infinite. As $|\acoup{Ae_\ell}{e_\ell}-\omega_g(A)|\geq \epsilon$ for all $\ell\in T$, there are infinitely many $\ell \in S$ such that $|\acoup{Ae_\ell}{e_\ell}-\omega_g(A)|\geq \epsilon$, and so $\acoup{Ae_\ell}{e_\ell}$ does not converge to $\omega_g(A)$ as $\ell \rightarrow \infty$ along $S$. As $S$ is an arbitrary subset of density one, this shows that $\Delta$ is not quantum ergodic. The proof is complete. 
\end{proof}

\begin{remark}
 The proof of Proposition~\ref{prop:Curved.flat-not-QE} is the analogue for NC tori of the well-known argument showing that the flat Laplacian of an ordinary torus is not quantum ergodic. Proposition~\ref{prop:Curved.flat-not-QE} is also consistent with the fact, observed in~\cite[Example~6.12]{HM:JFA25}, that the flat NC torus is not classically ergodic: the symbols of the form $f(|\xi|^{-1}\xi)$ are invariant under its geodesic flow. 
\end{remark}

The fact that the flat Laplacian is not quantum ergodic leads us to the following question. 

\begin{question}\label{ques:Curved.QE}
For which Riemannian metrics $g$ on $\T^n_\theta$ is the Laplace--Beltrami operator $\Delta_g$ quantum ergodic? 
\end{question}

More generally, it would be interesting to describe the \emph{quantum limits} of $\Delta_g$, i.e., the limit points of the functionals \mbox{$A\rightarrow \acoup{Ae_\ell}{e_\ell}_{\nu(g)}$} on $\Psi^0(\T^n_\theta)$ as $\ell\rightarrow \infty$. For ordinary flat tori the quantum limits were described by Jakobson~\cite{Ja:AM97} (see also~\cite{Ai:CMB13}). We also mention the recent quantum unique ergodicity result of Morin--Rivi\`ere~\cite{MR:DMJ} for magnetic Laplacians on the 2-torus. 

\section{Weyl Laws for Negative Order \psidos}\label{sec:Weyl.negative-order}
In this section, we use the Weyl laws of Section~\ref{sec:Weyl-elliptic} to establish spectral asymptotics for the singular values and the positive/negative eigenvalues of negative order \psidos. This is an analogue of a well-known result of Birman--Solomyak, whose version for NC tori was conjectured in~\cite{MP:AIM23}. 

In what follows, if $T$ is a compact operator, we denote by 
\begin{equation*}
 \mu_0(T)\geq \mu_1(T)\geq \cdots 
\end{equation*}
its singular values, i.e., the eigenvalues of $|T|=\sqrt{T^*T}$ counted with multiplicity. If $T$ is selfadjoint, we further denote by 
\begin{equation*}
 \lambda_0^\pm(T)\geq \lambda_1^\pm(T)\geq \cdots 
\end{equation*}
its positive/negative eigenvalues counted with multiplicity, i.e., $\lambda_j^\pm(T)=\mu_j(T_\pm)$, where $T_\pm:=\frac12(|T|\pm T)$ are the positive and negative parts of $T$. 

The weak Schatten classes $\sL_{p,\infty}$, $p>0$, are defined by
\begin{equation*}
 \sL_{p,\infty}:=\left\{T; \ \mu_j(T)=\op{O}\big(j^{-\frac1p}\big)\right\}. 
\end{equation*}
Recall that $\sL_{p,\infty}$ is a quasi-Banach ideal with quasi-norm, 
\begin{equation*}
 \|T\|_{p,\infty}:=\sup_{j\geq 0}\, (j+1)^{\frac1p}\mu_j(T), \qquad T\in \sL_{p,\infty}. 
\end{equation*}
For $p>1$ this quasi-norm is equivalent to a norm, and so $\sL_{p,\infty}$ is a Banach ideal. The separable part of $\sL_{p,\infty}$, i.e., the closure of the finite-rank operators, is 
\begin{equation*}
 \big(\sL_{p,\infty}\big)_0:=\left\{T; \ \mu_j(T)=\op{o}\big(j^{-\frac1p}\big)\right\}. 
\end{equation*}
We then have strict inclusions, 
\begin{equation*}
 \sL_{q,\infty}\subsetneq  \big(\sL_{p,\infty}\big)_0 \subsetneq \sL_{p,\infty} \qquad \text{for all $q<p$}. 
\end{equation*}
If $m>0$ and we set $p=nm^{-1}$, then by~\cite[Prop.~13.8]{HLP:FC2} (see also~\cite[Rem.~13.12]{HLP:FC2} and~\cite[Rem.~4.14]{Po:JMP20} for the case $p\leq 1$) we have
\begin{equation*}
 \Psi^{-m}(\T^n_\theta)\subseteq \sL_{p,\infty}. 
\end{equation*}
In particular, we see that 
\begin{equation*}
  \Psi^{-q}(\T^n_\theta)\subseteq  \big(\sL_{p,\infty}\big)_0 \qquad \text{for all $q>m$}. 
\end{equation*}

The aim of this section is to prove the following result. 

\begin{theorem}\label{thm:Weyl.negative-order}
 Let $Q\in \Psi^{-m}(\T^n_\theta)$, $m>0$, have principal symbol $\rho_{-m}(\xi)$, and set $p=nm^{-1}$. 
\begin{enumerate}
 \item We have 
 \begin{equation}\label{eq:Weyl.negative-order-singular-values}
 \lim_{j\rightarrow \infty} j^{\frac1p}\mu_j(Q)= \bigg( \frac{1}{n} \int_{\bS^{n-1}}\tau\big[ \left|\rho_{-m}(\xi)\right|^{p}\big]d\xi \bigg)^{\frac1p}. 
\end{equation}

\item If $Q^*=Q$, then 
 \begin{equation}\label{eq:Weyl.negative-order-eigenvalues}
 \lim_{j\rightarrow \infty} j^{\frac1p}\lambda_j^\pm(Q)= \bigg( \frac{1}{n} \int_{\bS^{n-1}}\tau\big[ \rho_{-m}(\xi)_\pm^{p}\big]d\xi \bigg)^{\frac1p},  
\end{equation}
where $\rho_{-m}(\xi)_\pm:=\frac12(|\rho_{-m}(\xi)|\pm \rho_{-m}(\xi))$ are the positive and negative parts of $\rho_{-m}(\xi)$. 
\end{enumerate}
\end{theorem}

The spectral asymptotics~(\ref{eq:Weyl.negative-order-singular-values})--(\ref{eq:Weyl.negative-order-eigenvalues}) are the exact analogues of the well-known asymptotics of Birman--Solomyak for negative order \psidos~\cite{BS:VLU77, BS:VLU79, BS:SMJ79}. These asymptotics were first established for compactly supported \psidos\ on $\R^n$ in~\cite{BS:VLU77, BS:VLU79}, and then for \psidos\ on closed manifolds in~\cite{BS:SMJ79}. We refer to, e.g.,~\cite{DR:LNM87, Gr:DMJ84, Gr:CPDE14, Po:JNCG23}, and the references therein, for alternative approaches and various generalizations. The asymptotics~(\ref{eq:Weyl.negative-order-eigenvalues}) were conjectured by Edward McDonald and the second-named author (see~\cite[Conjecture~7.1]{MP:AIM23}). They imply that the results of~\cite[Section~7]{MP:AIM23}, which were stated under that conjecture, hold unconditionally. We refer to~\cite{MP:AIM23} for their applications to semiclassical analysis on curved NC tori. 

A proof of~(\ref{eq:Weyl.negative-order-eigenvalues}) was recently given by Zhang~\cite{Zh:arXiv26}. His approach relies on the $C^*$-algebraic approach to the principal symbol of~\cite{MSZ:MA19, SZ:JOT18} and on the singular value asymptotics of Sukochev--Xiong--Zanin~\cite{SXZ:JFA23}. 

Our approach is different. It follows the approach of~\cite{Po:JNCG23} to Birman--Solomyak's asymptotics on closed manifolds, in which the asymptotics are deduced from Weyl laws for elliptic \psidos\ (see also Grubb~\cite[p.~512]{Gr:DMJ84} for a similar derivation of the singular value asymptotics). It was observed in~\cite{MP:AIM23} that~(\ref{eq:Weyl.negative-order-eigenvalues}) could be obtained by arguing along these lines. We shall see that Theorem~\ref{thm:Weyl.negative-order}, including the singular value asymptotics~(\ref{eq:Weyl.negative-order-singular-values}), follows from the Weyl law of Theorem~\ref{thm:NCRes.Weyls-law} alone. In particular, we remain within the pseudodifferential calculus. 

The idea is to approximate $Q^*Q$ modulo $(\sL_{\frac{p}2,\infty})_0$, and $Q_+$ modulo $(\sL_{p,\infty})_0$, by negative powers of absolute values of elliptic \psidos\ of order~$m$, whose singular values are governed by the Weyl law of Theorem~\ref{thm:NCRes.Weyls-law}. As in~\cite{Gr:DMJ84}, the singular value asymptotics~(\ref{eq:Weyl.negative-order-singular-values}) only require the perturbation theory of Birman--Solomyak. As in~\cite{Po:JNCG23}, the asymptotics~(\ref{eq:Weyl.negative-order-eigenvalues}) further require the inequality of Birman--Koplienko--Solomyak. 

The perturbation theory of Birman--Solomyak provides us with the following result. 

\begin{proposition}[Birman--Solomyak; see~{\cite[\S4]{BS:JFAA70}} and~{\cite[\S11.6]{BS:Book}}]\label{prop:Weyl.Birman-Solomyak-perturbation}
 Let $T\in \sL_{p,\infty}$, $p>0$, and assume there is a sequence $(T_\ell)_{\ell \geq 0}\subseteq  \sL_{p,\infty}$ such that 
\begin{equation*}
 T_\ell \longrightarrow T \qquad \text{in $\sL_{p,\infty}/\big(\sL_{p,\infty}\big)_0$}. 
\end{equation*}
If $\lim_{j\rightarrow \infty} j^{\frac1p}\mu_j(T_\ell)$ exists for every $\ell\geq 0$, then $\lim_{j\rightarrow \infty} j^{\frac1p}\mu_j(T)$ exists as well, and we have 
 \begin{equation*}
 \lim_{j\rightarrow \infty} j^{\frac1p}\mu_j(T) =\lim_{\ell \rightarrow \infty} \Big( \lim_{j\rightarrow \infty} j^{\frac1p}\mu_j(T_\ell)\Big). 
\end{equation*}
\end{proposition}

We also have the following reformulation of the Weyl law~(\ref{eq:NCRes.Weyls-law}). 

\begin{lemma}\label{lem:Weyl.inverse-reformulation}
 Let $P\in \Psi^m(\T^n_\theta)$, $m>0$, be elliptic with principal symbol $\rho_m(\xi)$, and set $p=nm^{-1}$. As $j\rightarrow \infty$ we have 
 \begin{equation*}
 \mu_j\big(|P|^{-1}\big) \sim \bigg( \frac{1}{n} \int_{\bS^{n-1}}\tau\big[ \left|\rho_{m}(\xi)\right|^{-p}\big]d\xi \bigg)^{\frac1p} j^{-\frac1p}, 
\end{equation*}
where $|P|^{-1}$ is the partial inverse of $|P|=\sqrt{P^*P}$. 
\end{lemma}
\begin{proof}
 By Corollary~\ref{cor:NCRes.Weyls-law-absolute-value} and Remark~\ref{rmk:NCRes.Weyls-law-eigenvalues}, as $j\rightarrow \infty$ we have 
 \begin{equation}\label{eq:Weyl.absolute-value-eigenvalue-asymptotics}
 \lambda_j\left(|P|\right) \sim \bigg( \frac{1}{n} \int_{\bS^{n-1}}\tau\big[ \left|\rho_{m}(\xi)\right|^{-p}\big]d\xi \bigg)^{-\frac1p} j^{\frac1p}. 
\end{equation}
As $|P|^{-1}$ is a positive operator whose non-zero eigenvalues are the inverses of the non-zero eigenvalues of $|P|$, if we set $N_0=\dim \ker |P|=\dim \ker P$, then we have
\begin{equation*}
 \mu_j\big(|P|^{-1}\big)=\lambda_{j+N_0}\left(|P|\right)^{-1} \qquad \text{for all $j\geq 0$}. 
\end{equation*}
Combining this with~(\ref{eq:Weyl.absolute-value-eigenvalue-asymptotics}) then gives the result. 
\end{proof}

In what follows, we let $Q\in \Psi^{-m}(\T^n_\theta)$, $m>0$, have principal symbol $\rho_{-m}(\xi)$, and we set $p=nm^{-1}$. For $\epsilon>0$, we set
 \begin{equation}\label{eq:Weyl.q-epsilon}
 \eta_\epsilon(\xi)=\Big( \rho_{-m}(\xi)^*\rho_{-m}(\xi) +\epsilon |\xi|^{-2m}\Big)^{\frac12}, \qquad \xi \neq 0. 
\end{equation}
We also let $P_\epsilon\in \Psi^{m}(\T^n_\theta)$ have principal symbol $\eta_\epsilon(\xi)^{-1}$. As $\eta_\epsilon(\xi)^{-1}$ is invertible for all $\xi \neq 0$, the operator $P_\epsilon$ is elliptic. 

\begin{proof}[Proof of the first part of Theorem~\ref{thm:Weyl.negative-order}]
Let $\Delta=\delta_1^2+\cdots +\delta_n^2$ be the flat Laplacian of $\T^n_\theta$. Here $\Delta^{-m}$ is an operator in $\Psi^{-2m}(\T^n_\theta)$ with principal symbol $|\xi|^{-2m}$, and so it is contained in $\sL_{\frac{p}2,\infty}$. Thus, as $\epsilon \rightarrow 0^+$ we have
 \begin{equation}\label{eq:Weyl.QQ-epsilon-convergence}
 Q^*Q+\epsilon\Delta^{-m} \longrightarrow Q^*Q \qquad \text{in $\sL_{\frac{p}2,\infty}$}. 
\end{equation}
We also observe that $Q^*Q+\epsilon\Delta^{-m}$ is an operator in $\Psi^{-2m}(\T^n_\theta)$ whose principal symbol is equal to
\begin{equation*}
 \rho_{-m}(\xi)^*\rho_{-m}(\xi) +\epsilon |\xi|^{-2m} = \eta_\epsilon(\xi)^2. 
\end{equation*}
Note that, by Corollary~\ref{cor:powers.absolute-value}, the operator $|P_\epsilon|^{-2}=(|P_\epsilon|^{-1})^2$ is contained in $\Psi^{-2m}(\T^n_\theta)$ and has principal symbol $|\eta_\epsilon(\xi)^{-1}|^{-2}=\eta_\epsilon(\xi)^2$. Therefore, we see that
\begin{equation}\label{eq:Weyl.difference-squares}
 \big(Q^*Q+\epsilon\Delta^{-m}\big) - |P_\epsilon|^{-2}\in \Psi^{-(2m+1)}(\T^n_\theta)\subseteq \sL_{n(2m+1)^{-1},\infty} \subseteq \big(\sL_{\frac{p}2,\infty}\big)_0. 
\end{equation}
Combining this with~(\ref{eq:Weyl.QQ-epsilon-convergence}) shows that, as $\epsilon \rightarrow 0^+$, we have
\begin{equation*}
 |P_\epsilon|^{-2} \longrightarrow Q^*Q \qquad \text{in $\sL_{\frac{p}2,\infty}/\big(\sL_{\frac{p}2,\infty}\big)_0$}. 
\end{equation*}

We have $\mu_j(|P_\epsilon|^{-2})=\mu_j(|P_\epsilon|^{-1})^2$ for all $j\geq 0$. Moreover, as $\eta_\epsilon(\xi)^{-1}$ is positive, we have $|\eta_\epsilon(\xi)^{-1}|^{-p}=\eta_\epsilon(\xi)^p$. Thus, by Lemma~\ref{lem:Weyl.inverse-reformulation} we have 
 \begin{equation*}
 \lim_{j\rightarrow \infty} j^{\frac2p}\mu_j\big(|P_\epsilon|^{-2}\big)= \bigg( \frac{1}{n} \int_{\bS^{n-1}}\tau\big[ \eta_\epsilon(\xi)^{p}\big]d\xi \bigg)^{\frac2p}. 
\end{equation*}
Proposition~\ref{prop:Weyl.Birman-Solomyak-perturbation} (with $\frac{p}2$ in place of $p$) then ensures that 
\begin{equation*}
  \lim_{j\rightarrow \infty} j^{\frac2p}\mu_j(Q^*Q)  = \lim_{\epsilon \rightarrow 0^+} \bigg( \frac{1}{n} \int_{\bS^{n-1}}\tau\big[ \eta_\epsilon(\xi)^{p}\big]d\xi \bigg)^{\frac2p}. 
\end{equation*}
As $\mu_j(Q^*Q)=\mu_j(Q)^2$ for all $j\geq 0$, we deduce that
\begin{equation}\label{eq:Weyl.negative-order-limit-epsilon}
  \lim_{j\rightarrow \infty} j^{\frac1p}\mu_j(Q) = \lim_{\epsilon \rightarrow 0^+} \bigg( \frac{1}{n} \int_{\bS^{n-1}}\tau\big[ \eta_\epsilon(\xi)^{p}\big]d\xi \bigg)^{\frac1p}. 
\end{equation}

It remains to identify the above limit as $\epsilon \rightarrow 0^+$. Given any $\xi \in \bS^{n-1}$, we have 
\begin{equation*}
 \eta_\epsilon(\xi)^p= \big( |\rho_{-m}(\xi)|^2+\epsilon\big)^{\frac{p}2}. 
\end{equation*}
As the functions $(t^2+\epsilon)^{\frac{p}2}$ converge to $|t|^p$ uniformly on $\Sp(|\rho_{-m}(\xi)|)$ as $\epsilon \rightarrow 0^+$, we deduce that as $\epsilon \rightarrow 0^+$ we have
\begin{equation*}
 \eta_\epsilon(\xi)^p \longrightarrow  |\rho_{-m}(\xi)|^p \qquad \text{in $C(\T^n_\theta)$}. 
\end{equation*}
Applying $\tau$ shows that as $\epsilon \rightarrow 0^+$ we have
\begin{equation*}
 \tau\big[\eta_\epsilon(\xi)^p\big] \longrightarrow \tau\big[ |\rho_{-m}(\xi)|^p\big] \qquad \text{for every $\xi \in \bS^{n-1}$}. 
\end{equation*}
As the functions $\tau[\eta_\epsilon(\xi)^p]$, $\epsilon>0$, decrease as $\epsilon$ decreases to $0$, we deduce that
\begin{equation*}
 \int_{\bS^{n-1}}\tau\big[ \eta_\epsilon(\xi)^{p}\big]d\xi \longrightarrow  \int_{\bS^{n-1}}\tau\big[  |\rho_{-m}(\xi)|^p\big]d\xi \qquad \text{as $\epsilon \rightarrow 0^+$}. 
\end{equation*}
Combining this with~(\ref{eq:Weyl.negative-order-limit-epsilon}) gives the spectral asymptotics~(\ref{eq:Weyl.negative-order-singular-values}). This proves the first part of Theorem~\ref{thm:Weyl.negative-order}. 
\end{proof}

In order to prove the second part of Theorem~\ref{thm:Weyl.negative-order} we further need the following version of the celebrated inequality of Birman--Koplienko--Solomyak. 

\begin{proposition}[BKS Inequality~{\cite[Thm.~3]{BKS:IVUZM75}}]\label{prop:Weyl.BKS-inequality}
 Let $A$ and $B$ be non-negative selfadjoint operators such that $A-B\in \sL_{\frac{p}2,\infty}$, $p>0$. Then $A^{\frac12}-B^{\frac12}\in \sL_{p,\infty}$, and we have 
 \begin{equation*}
 \big\|A^{\frac12}-B^{\frac12}\big\|_{p,\infty} \leq C_p \left\|A-B\right\|_{\frac{p}2,\infty}^{\frac12}, 
\end{equation*}
where the constant $C_p$ depends only on $p$. 
\end{proposition}

\begin{remark}\label{rmk:Weyl.BKS-consequences}
 The BKS inequality has the following consequences: 
\begin{enumerate}
 \item[(i)] If $A^*A-B^*B\in \sL_{q,\infty}$ for some $q<\frac{p}2$, then 
 \begin{equation*}
 |A|-|B|\in  \big(\sL_{p,\infty}\big)_0. 
\end{equation*}

\item[(ii)] If $A_\ell^*A_\ell \rightarrow B^*B$ in $\sL_{\frac{p}2,\infty}$, then 
\begin{equation*}
 |A_\ell|\longrightarrow |B| \qquad \text{in $\sL_{p,\infty}$}. 
\end{equation*}
\end{enumerate}
\end{remark}

As in~\cite{Po:JNCG23}, the proof of the second part of Theorem~\ref{thm:Weyl.negative-order} is based on the following observation. 

\begin{lemma}\label{lem:Weyl.approximation-absolute-value}
 Assume that $Q^*=Q$. For $\epsilon>0$, set
 \begin{equation}\label{eq:Weyl.q-tilde-epsilon}
 \tilde{\eta}_\epsilon(\xi)=\frac12 \big( \eta_\epsilon(\xi)+ \rho_{-m}(\xi)\big), \qquad \xi \neq 0,   
\end{equation}
where $\eta_\epsilon(\xi)$ is given by~(\ref{eq:Weyl.q-epsilon}), and let $\tilde{P}_\epsilon\in \Psi^{m}(\T^n_\theta)$ have principal symbol $\tilde{\eta}_\epsilon(\xi)^{-1}$. Then $\tilde{P}_\epsilon$ is elliptic, and as $\epsilon \rightarrow 0^+$ we have
\begin{equation*}
 |\tilde{P}_\epsilon|^{-1} \longrightarrow Q_+ \qquad \text{in $\sL_{p,\infty}/\big(\sL_{p,\infty}\big)_0$}. 
\end{equation*}
\end{lemma}
\begin{proof}
 Set $\tilde{Q}_\epsilon=\sqrt{Q^2+\epsilon\Delta^{-m}}$. As $Q^*Q=Q^2=|Q|^2$, it follows from~(\ref{eq:Weyl.QQ-epsilon-convergence}) that $\tilde{Q}_\epsilon^2 \rightarrow |Q|^2$ in $\sL_{\frac{p}2,\infty}$ as $\epsilon \rightarrow 0^+$. Remark~\ref{rmk:Weyl.BKS-consequences}(ii) then implies that, as $\epsilon \rightarrow 0^+$, we have
\begin{equation}\label{eq:Weyl.Q-tilde-epsilon-convergence}
 \tilde{Q}_\epsilon \longrightarrow |Q| \qquad \text{in $\sL_{p,\infty}$}. 
\end{equation}
Moreover, by~(\ref{eq:Weyl.difference-squares}) the difference $\tilde{Q}_\epsilon^2 - (|P_\epsilon|^{-1})^2$ is contained in $\sL_{n(2m+1)^{-1},\infty}$. As $n(2m+1)^{-1}<\frac{p}2$, Remark~\ref{rmk:Weyl.BKS-consequences}(i) then implies that
\begin{equation*}
 \tilde{Q}_\epsilon - |P_\epsilon|^{-1}\in \big(\sL_{p,\infty}\big)_0. 
\end{equation*}
Combining this with~(\ref{eq:Weyl.Q-tilde-epsilon-convergence}) then shows that, as $\epsilon \rightarrow 0^+$, we have
\begin{equation}\label{eq:Weyl.absolute-value-P-epsilon-convergence}
 |P_\epsilon|^{-1} \longrightarrow |Q| \qquad \text{in $\sL_{p,\infty}/\big(\sL_{p,\infty}\big)_0$}. 
\end{equation}

As $Q^*=Q$, the principal symbol $\rho_{-m}(\xi)$ is selfadjoint, and so $\eta_\epsilon(\xi)=(\rho_{-m}(\xi)^2+\epsilon|\xi|^{-2m})^{\frac12}$ and $\tilde{\eta}_\epsilon(\xi)$ are functions of $\rho_{-m}(\xi)$. As $\frac12(\sqrt{t^2+\epsilon|\xi|^{-2m}}+t)>0$ for all $t\in \R$, we see that $\tilde{\eta}_\epsilon(\xi)$ is positive and invertible for all $\xi \neq 0$. In particular, the operator $\tilde{P}_\epsilon$ is elliptic. Moreover, it follows from~(\ref{eq:Weyl.absolute-value-P-epsilon-convergence}) that, as $\epsilon \rightarrow 0^+$, we have
\begin{equation}\label{eq:Weyl.positive-part-convergence}
 \frac12\big(|P_\epsilon|^{-1}+Q\big) \longrightarrow \frac12\big(|Q|+Q\big)=Q_+ \qquad \text{in $\sL_{p,\infty}/\big(\sL_{p,\infty}\big)_0$}. 
\end{equation}
Note that $\frac12(|P_\epsilon|^{-1}+Q)$ is an operator in $\Psi^{-m}(\T^n_\theta)$ whose principal symbol is equal to
\begin{equation*}
 \frac12 \big( \eta_\epsilon(\xi)+ \rho_{-m}(\xi)\big)=\tilde{\eta}_\epsilon(\xi). 
\end{equation*}
By Corollary~\ref{cor:powers.absolute-value} the operator $|\tilde{P}_\epsilon|^{-1}$ is in $\Psi^{-m}(\T^n_\theta)$ and its principal symbol is $|\tilde{\eta}_\epsilon(\xi)^{-1}|^{-1}=\tilde{\eta}_\epsilon(\xi)$. Thus, it has the same principal symbol as $\frac12(|P_\epsilon|^{-1}+Q)$, and so
\begin{equation*}
 |\tilde{P}_\epsilon|^{-1} - \frac12\big(|P_\epsilon|^{-1}+Q\big) \in \Psi^{-(m+1)}(\T^n_\theta)\subseteq \big(\sL_{p,\infty}\big)_0. 
\end{equation*}
Combining this with~(\ref{eq:Weyl.positive-part-convergence}) shows that $|\tilde{P}_\epsilon|^{-1} \rightarrow Q_+$ in $\sL_{p,\infty}/(\sL_{p,\infty})_0$. The proof is complete. 
\end{proof}

We are now in a position to prove the second part of Theorem~\ref{thm:Weyl.negative-order}. 

\begin{proof}[Proof of the second part of Theorem~\ref{thm:Weyl.negative-order}]
Suppose that $Q^*=Q$. Lemma~\ref{lem:Weyl.approximation-absolute-value} shows that $|\tilde{P}_\epsilon|^{-1}$ converges to $Q_+$ in $\sL_{p,\infty}/(\sL_{p,\infty})_0$, where $\tilde{P}_\epsilon\in \Psi^{m}(\T^n_\theta)$ has principal symbol $\tilde{\eta}_\epsilon(\xi)^{-1}$ and $\tilde{\eta}_\epsilon(\xi)$ is given by~(\ref{eq:Weyl.q-tilde-epsilon}). Furthermore, as $\tilde{\eta}_\epsilon(\xi)^{-1}$ is positive, by Lemma~\ref{lem:Weyl.inverse-reformulation} again we have 
 \begin{equation*}
 \lim_{j\rightarrow \infty} j^{\frac1p}\mu_j\big(|\tilde{P}_\epsilon|^{-1}\big)= \bigg( \frac{1}{n} \int_{\bS^{n-1}}\tau\big[ \tilde{\eta}_\epsilon(\xi)^{p}\big]d\xi \bigg)^{\frac1p}. 
\end{equation*}
Therefore, by using Proposition~\ref{prop:Weyl.Birman-Solomyak-perturbation} as above we get
\begin{equation}\label{eq:Weyl.negative-order-limit-epsilon-positive-part}
  \lim_{j\rightarrow \infty} j^{\frac1p}\lambda_j^+(Q)=  \lim_{j\rightarrow \infty} j^{\frac1p}\mu_j\left(Q_+\right) 
  = \lim_{\epsilon \rightarrow 0^+} \bigg( \frac{1}{n} \int_{\bS^{n-1}}\tau\big[ \tilde{\eta}_\epsilon(\xi)^{p}\big]d\xi \bigg)^{\frac1p}. 
\end{equation}

Given any $\xi \in \bS^{n-1}$, we have 
\begin{equation*}
 \tilde{\eta}_\epsilon(\xi)^p= \Big[\frac12 \big( \eta_\epsilon(\xi)+ \rho_{-m}(\xi)\big)\Big]^p = \Big( \frac12  \big( |\rho_{-m}(\xi)|^2+\epsilon\big)^{\frac{1}2} + \frac12 \rho_{-m}(\xi)\Big)^p. 
\end{equation*}
As $\epsilon \rightarrow 0^+$ and uniformly on $\Sp(\rho_{-m}(\xi))$, we have 
\begin{equation*}
 \Big( \frac12  \big( |t|^2+\epsilon\big)^{\frac{1}2} + \frac12 t\Big)^p \longrightarrow \Big( \frac12  |t| + \frac12 t\Big)^p=t_+^p. 
\end{equation*}
Thus, for any $\xi \in \bS^{n-1}$, as $\epsilon \rightarrow 0^+$ we have
\begin{equation*}
 \tilde{\eta}_\epsilon(\xi)^p \longrightarrow  \rho_{-m}(\xi)_+^p \qquad \text{in $C(\T^n_\theta)$}. 
\end{equation*}
By arguing as above we then deduce that as $\epsilon \rightarrow 0^+$ we have
\begin{equation*}
 \int_{\bS^{n-1}}\tau\big[ \tilde{\eta}_\epsilon(\xi)^{p}\big]d\xi \longrightarrow  \int_{\bS^{n-1}}\tau\big[  \rho_{-m}(\xi)_+^p\big]d\xi. 
\end{equation*}
Combining this with~(\ref{eq:Weyl.negative-order-limit-epsilon-positive-part}) gives the spectral asymptotics~(\ref{eq:Weyl.negative-order-eigenvalues}) for the positive eigenvalues $\lambda_j^+(Q)$. Replacing $Q$ by $-Q$ gives the spectral asymptotics for the negative eigenvalues $\lambda_j^-(Q)$. The proof is complete. 
\end{proof}

\begin{remark}\label{rmk:Weyl.negative-order-counting-functions}
 The spectral asymptotics~(\ref{eq:Weyl.negative-order-singular-values})--(\ref{eq:Weyl.negative-order-eigenvalues}) can be reformulated in terms of counting functions as follows: 
\begin{enumerate}
 \item[(i)] Set 
 \begin{equation*}
 \nu(Q;\lambda):=\#\left\{j; \ \mu_j(Q)>\lambda\right\}, \qquad \lambda>0. 
\end{equation*}
Then the singular value asymptotics~(\ref{eq:Weyl.negative-order-singular-values}) are equivalent to 
\begin{equation*}
 \lim_{\lambda \rightarrow 0^+} \lambda^p \nu(Q;\lambda)= \frac{1}{n} \int_{\bS^{n-1}}\tau\big[ \left|\rho_{-m}(\xi)\right|^{p}\big]d\xi. 
\end{equation*}

\item[(ii)] Assume that $Q^*=Q$, and set 
\begin{equation*}
 N^\pm(Q;\lambda):=\#\left\{j; \ \lambda_j^\pm(Q)>\lambda\right\}, \qquad \lambda>0. 
\end{equation*}
Then the spectral asymptotics~(\ref{eq:Weyl.negative-order-eigenvalues}) are equivalent to 
\begin{equation*}
 \lim_{\lambda \rightarrow 0^+} \lambda^p N^\pm(Q;\lambda)= \frac{1}{n} \int_{\bS^{n-1}}\tau\big[ \rho_{-m}(\xi)_\pm^{p}\big]d\xi. 
\end{equation*}
\end{enumerate}
\end{remark}

\section{Connes' Trace Theorem}\label{sec:trace-theorem}
In this section, we explain how the spectral asymptotics of Theorem~\ref{thm:Weyl.negative-order} yield a version of Connes' trace theorem for NC tori in terms of spectral measurability, which is a stronger property than strong measurability. For curved NC tori this further shows that the limits in the local and microlocal Weyl laws of Section~\ref{sec:Curved} are given by Connes' integral. In particular, the functional $\omega_g$ of Section~\ref{subsec:Curved.QE}, against which quantum ergodicity is tested, is the normalized NC integral $A\rightarrow \big(\bint \Delta_g^{-\frac{n}{2}}\big)^{-1}\bint A\Delta_g^{-\frac{n}{2}}$. We also establish a direct relationship between the NC integral and the Ces\`aro means of the microlocal Weyl law, which holds for arbitrary bounded operators and does not involve the noncommutative residue. 

\subsection{Connes' integration and spectral measurability} 
In Connes' quantized calculus~\cite{Co:NCG} compact operators play the role of infinitesimals, and the order of an infinitesimal is governed by the rate of decay of its singular values. Namely, a compact operator $T$ is an \emph{infinitesimal of order} $\alpha>0$ if $\mu_j(T)=\op{O}(j^{-\alpha})$. Equivalently, $T$ is in the weak Schatten class $\sL_{p,\infty}$ with $p=\alpha^{-1}$ (see Section~\ref{sec:Weyl.negative-order}). In particular, the infinitesimals of order~$1$ are the operators in the \emph{weak trace class} $\sL_{1,\infty}$. 

Given a compact operator $T$, an \emph{eigenvalue sequence} for $T$ is a sequence $(\lambda_j(T))_{j\geq 0}$ that lists the non-zero eigenvalues of $T$, each repeated according to its algebraic multiplicity (and completed by zeros if needed), in such a way that $|\lambda_0(T)|\geq |\lambda_1(T)|\geq \cdots$. If $T\geq 0$, then $\lambda_j(T)=\mu_j(T)$ for all $j\geq 0$. 

The role of the integral is then played by positive traces on $\sL_{1,\infty}$, and more especially Dixmier traces~\cite{Di:CRAS66}. For any operator $A\in \sL_{1,\infty}$ they are given by
\begin{equation*}
 \op{Tr}_\omega(A)={\lim}_\omega  \frac{1}{\log N}\sum_{j<N} \lambda_j(A), 
\end{equation*}
where $(\lambda_j(A))_{j\geq 0}$ is any eigenvalue sequence for $A$, and ${\lim}_\omega$ is an extended limit, i.e., a positive linear form on $\ell_\infty$ that agrees with the usual limit on convergent sequences (see~\cite[Thm.~6.1.2]{LSZ:Book} and~\cite[Prop.~2.10]{Po:JNCG23}). Dixmier traces vanish on trace-class operators, and in particular on infinitesimals of order~$>1$. Therefore, unlike the usual trace, they neglect infinitesimals of higher order, as an integral should. 

An operator $A\in \sL_{1,\infty}$ is called \emph{measurable} if all Dixmier traces take the same value on $A$. Equivalently,
\begin{equation*}
 \bint A := \lim_{N\rightarrow \infty}  \frac{1}{\log N}\sum_{j<N} \lambda_j(A)\ \text{exists}, 
\end{equation*}
where $(\lambda_j(A))_{j\geq 0}$ is any eigenvalue sequence for $A$ (see~\cite{LSZ:Book, Po:JNCG23}). The limit $\bint A$ is the \emph{NC integral} of $A$. We say that $A$ is \emph{strongly measurable} if all positive normalized traces take the same value on $A$. Here a trace $\varphi$ on $\sL_{1,\infty}$ is called \emph{normalized} if $\varphi(T_0)=1$ for any positive operator $T_0\in \sL_{1,\infty}$ such that $\mu_j(T_0)=(j+1)^{-1}$ for all $j\geq 0$. In particular, the Dixmier traces are positive normalized traces, and so strong measurability implies measurability. 

Strong measurability is closely related to Weyl laws. A selfadjoint operator $A\in \sL_{1,\infty}$ is called \emph{spectrally measurable} if the limits $\lim_{j\rightarrow \infty}j\lambda_j^\pm(A)$ both exist. An arbitrary operator $A\in \sL_{1,\infty}$ is called spectrally measurable if its real part $\Re A=\frac12(A+A^*)$ and its imaginary part $\Im A=\frac1{2i}(A-A^*)$ are both spectrally measurable. Spectral measurability implies strong measurability (see, e.g.,~\cite[Prop.~5.12]{Po:JNCG23}), but the converse does not hold (see, e.g.,~\cite{PT:Part2}). In particular, if $A$ is selfadjoint and spectrally measurable, then
\begin{equation}\label{eq:trace.bint-Weyl}
 \bint A= \lim_{j\rightarrow \infty}j\lambda_j^+(A)- \lim_{j\rightarrow \infty}j\lambda_j^-(A). 
\end{equation}
In addition, if $\lim_{j\rightarrow \infty}j\mu_j(A)$ exists, then $|A|$ is spectrally measurable, and we have 
\begin{equation}\label{eq:trace.bint-abs}
 \bint |A| = \lim_{j\rightarrow \infty}j\mu_j(A). 
\end{equation}
Note that spectral measurability involves real and imaginary parts, and so it depends on the inner product of the Hilbert space. We refer to~\cite{LSZ:Book, Po:JNCG23, PT:Part1} for more details. 

\subsection{Connes' trace theorem} 
As mentioned in Section~\ref{sec:Weyl.negative-order}, every operator in $\Psi^{-n}(\T^n_\theta)$ is in the weak trace class $\sL_{1,\infty}$. 

\begin{theorem}\label{thm:trace.trace-theorem}
 Let $Q\in \Psi^{-n}(\T^n_\theta)$ have principal symbol $\rho_{-n}(\xi)$. Then $Q$ and $|Q|$ are spectrally measurable, and we have
\begin{gather}
 \bint Q=\frac{1}{n}\Res[Q]=\frac{1}{n}\int_{\bS^{n-1}}\tau\big[\rho_{-n}(\xi)\big]d\xi, \label{eq:trace.trace-formula}\\
 \bint |Q|= \frac{1}{n}\int_{\bS^{n-1}}\tau\big[\left|\rho_{-n}(\xi)\right|\big]d\xi. \label{eq:trace.trace-formula-abs}
\end{gather}
\end{theorem}
\begin{proof}
 Suppose that $Q^*=Q$, so that $\rho_{-n}(\xi)^*=\rho_{-n}(\xi)$ (\cf\ Proposition~\ref{prop:PsiDOs.adjoint}). By Theorem~\ref{thm:Weyl.negative-order} (with $m=n$ and $p=1$) we have
\begin{equation*}
 \lim_{j\rightarrow \infty} j\lambda_j^\pm(Q)=  \frac{1}{n} \int_{\bS^{n-1}}\tau\big[ \rho_{-n}(\xi)_\pm\big]d\xi. 
\end{equation*}
Thus, $Q$ is spectrally measurable. Moreover, by using~(\ref{eq:trace.bint-Weyl}) we get
\begin{equation*}
 \bint Q=  \frac{1}{n} \int_{\bS^{n-1}}\tau\big[ \rho_{-n}(\xi)_+\big]d\xi - \frac{1}{n} \int_{\bS^{n-1}}\tau\big[ \rho_{-n}(\xi)_-\big]d\xi =  \frac{1}{n} \int_{\bS^{n-1}}\tau\big[ \rho_{-n}(\xi)\big]d\xi, 
\end{equation*}
where we have used the fact that $\rho_{-n}(\xi)_+-\rho_{-n}(\xi)_-=\rho_{-n}(\xi)$. As $Q$ has order~$-n$, we have $c_Q=\int_{\bS^{n-1}}\rho_{-n}(\xi)d\xi$, and so by~(\ref{eq:NCresidue.NCresidue-definition}) we get
\begin{equation*}
 \Res[Q]=\tau\big[c_Q\big]= \int_{\bS^{n-1}}\tau\big[ \rho_{-n}(\xi)\big]d\xi. 
\end{equation*}
This gives~(\ref{eq:trace.trace-formula}). 

In general, by Proposition~\ref{prop:PsiDOs.adjoint} the adjoint $Q^*$ is an operator in $\Psi^{-n}(\T^n_\theta)$, and so $\Re Q=\frac12(Q+Q^*)$ and $\Im Q=\frac{1}{2i}(Q-Q^*)$ are selfadjoint operators in $\Psi^{-n}(\T^n_\theta)$. Therefore, by the first part of the proof they are spectrally measurable, and we have $\bint \Re Q=\frac1n \Res[\Re Q]$ and $\bint \Im Q=\frac1n \Res[\Im Q]$. Thus, $Q$ is spectrally measurable. Moreover, as $Q=\Re Q+i\Im Q$ and the noncommutative residue is a linear functional, we get
\begin{equation*}
 \bint Q= \bint \Re Q +i\bint \Im Q= \frac{1}{n}\Res\big[\Re Q\big]+\frac{i}{n}\Res\big[\Im Q\big]=\frac{1}{n}\Res[Q]. 
\end{equation*}
As above, we have $\Res[Q]= \int_{\bS^{n-1}}\tau[ \rho_{-n}(\xi)]d\xi$ by~(\ref{eq:NCresidue.NCresidue-definition}), and so this gives~(\ref{eq:trace.trace-formula}). 

Finally, by Theorem~\ref{thm:Weyl.negative-order} we have 
\begin{equation*}
 \lim_{j\rightarrow \infty} j\mu_j(Q)= \frac{1}{n} \int_{\bS^{n-1}}\tau\big[ |\rho_{-n}(\xi)|\big]d\xi. 
\end{equation*}
Combining this with~(\ref{eq:trace.bint-abs}) shows that $|Q|$ is spectrally measurable and gives~(\ref{eq:trace.trace-formula-abs}). The proof is complete. 
\end{proof}

\begin{remark}
 The strong measurability of the operators in $\Psi^{-n}(\T^n_\theta)$ and the trace formula~(\ref{eq:trace.trace-formula}) were established in~\cite[Thm.~8.1]{Po:JMP20}. Measurability and the trace formula for Dixmier traces were obtained earlier in dimensions $n=2$ and $n=4$ by Fathizadeh--Khalkhali~\cite{FK:LMP13, FK:JNCG15}. A trace formula for operators $A\Delta^{-n/2}$, where $A$ ranges over a $C^*$-algebra of zeroth order operators, is given in~\cite[Thm.~6.5]{MSZ:MA19}. Theorem~\ref{thm:trace.trace-theorem} refines these results in the sense that it provides spectral measurability. Note that $|Q|$ need not be a \psido. 
\end{remark}

\begin{remark}
 The eigenvalue and singular value asymptotics of Liu--Zhang~\cite[Thm.~5.3]{LZ:arXiv26} include the case of classical \psidos\ of order~$-n$. They are obtained by using the $C^*$-algebraic approach to the principal symbol and the results of~\cite{Zh:arXiv26}, and they are used in~\cite{LZ:arXiv26} to get trace formulas for all continuous normalized traces. Spectral measurability is not discussed there. 
\end{remark}

\subsection{Curved NC tori}\label{subsec:trace.curved} 
Let $g$ be a Riemannian metric on $\T^n_\theta$. We use the notation of Section~\ref{sec:Curved}. In particular, the Laplace--Beltrami operator $\Delta_g$ is selfadjoint on $L_2(\T^n_\theta;\nu(g))$, and $(e_\ell)_{\ell\geq 0}$ is an orthonormal eigenbasis of $L_2(\T^n_\theta;\nu(g))$ such that $\Delta_ge_\ell=\lambda_\ell(\Delta_g)e_\ell$ for all $\ell \geq 0$. In what follows spectral measurability is meant with respect to the inner product of $L_2(\T^n_\theta;\nu(g))$. 

\begin{proposition}\label{cor:trace.curved}
 Let $A\in \Psi^0(\T^n_\theta)$ have principal symbol $\rho_0(\xi)$. Then the operator $A\Delta_g^{-\frac{n}{2}}$ is spectrally measurable on $L_2(\T^n_\theta;\nu(g))$, and we have
\begin{equation}\label{eq:trace.curved}
 \bint A\Delta_g^{-\frac{n}{2}}= \frac{1}{n}\Res\big[A\Delta_g^{-\frac{n}{2}}\big]= \frac{1}{n}\int_{\bS^{n-1}}\tau \big[\rho_0(\xi)\nu(g)^{-\frac12}|\xi|^{-n}_g\nu(g)^{\frac12}\big] {d}\xi. 
\end{equation}
\end{proposition}
\begin{proof}
 Set $Q=A\Delta_g^{-\frac{n}{2}}$. As mentioned in the proof of Theorem~\ref{thm:Curved.microlocal-Weyl}, this is an operator in $\Psi^{-n}(\T^n_\theta)$ with principal symbol $\rho_0(\xi)\nu(g)^{-\frac12}|\xi|_g^{-n}\nu(g)^{\frac12}$. As mentioned in Section~\ref{sec:Weyl-elliptic} (see also~\cite{MP:AIM23, Po:JMP20}), the left-multiplication by $\nu(g)^{\frac12}$ is a unitary operator from $L_2(\T^n_\theta;\nu(g))$ onto $L_2(\T^n_\theta)$. Under this unitary operator $Q$ corresponds to $\hat{Q}:=\nu(g)^{\frac12}Q\nu(g)^{-\frac12}$, which is an operator in $\Psi^{-n}(\T^n_\theta)$ with principal symbol $\nu(g)^{\frac12}\rho_0(\xi)\nu(g)^{-\frac12}|\xi|_g^{-n}$. By Theorem~\ref{thm:trace.trace-theorem} the operator $\hat{Q}$ is spectrally measurable on $L_2(\T^n_\theta)$. As unitary operators preserve real and imaginary parts and eigenvalue sequences, it follows that $Q$ is spectrally measurable on $L_2(\T^n_\theta;\nu(g))$ and has the same NC integral as $\hat{Q}$. Thus, by using~(\ref{eq:trace.trace-formula}) and the trace property of $\tau$ we get
\begin{equation*}
 \bint Q=\frac{1}{n}\Res\big[\hat{Q}\big] = \frac{1}{n}\int_{\bS^{n-1}}\tau \big[\rho_0(\xi)\nu(g)^{-\frac12}|\xi|^{-n}_g\nu(g)^{\frac12}\big] {d}\xi =\frac{1}{n}\Res[Q]. 
\end{equation*}
This gives~(\ref{eq:trace.curved}). The proof is complete. 
\end{proof}

\begin{remark}
 By Theorem~\ref{thm:Curved.microlocal-Weyl} the right-hand side of~(\ref{eq:trace.curved}) is the limit in the microlocal Weyl law~(\ref{eq:Curved.microlocal-Weyl}). Thus, for all $A\in \Psi^0(\T^n_\theta)$, we have 
\begin{equation*}
 \lim_{\lambda \rightarrow \infty} \lambda^{-\frac{n}2} \!\!\!\sum_{\lambda_\ell(\Delta_g)< \lambda} \acoup{Ae_\ell}{e_\ell}_{\nu(g)} = \bint A\Delta_g^{-\frac{n}{2}}. 
\end{equation*}
That is, the limits in the microlocal Weyl law are given by the NC integral. The same holds on closed Riemannian manifolds, where it follows by combining the microlocal Weyl law with Connes' trace theorem. 
\end{remark}

Recall that if $(M^n,g)$ is a closed Riemannian manifold with Laplacian $\Delta_g$, then Connes' integration formula asserts that, for every $f\in C^\infty(M)$, the operator $f\Delta_g^{-\frac{n}{2}}$ is strongly measurable, and we have 
\begin{equation*}
 \bint f\Delta_g^{-\frac{n}{2}}= c(n)\int_M f(x)d\nu_g(x), 
\end{equation*}
where $\nu_g$ is the Riemannian measure (see~\cite{Co:CMP88} and~\cite[Cor.~7.24]{KLPS:AIM13}). Thus, the NC integral recaptures the Riemannian measure. 

In what follows, given any $a\in C^\infty(\T^n_\theta)$, we set $a^\circ:=\nu(g)^{-\frac12}a\nu(g)^{\frac12}$. Under the unitary operator $\nu(g)^{\frac12}:L_2(\T^n_\theta;\nu(g))\rightarrow L_2(\T^n_\theta)$, the left-multiplication by $a^\circ$ corresponds to the left-multiplication by $a$, and so $a\rightarrow a^\circ$ is a $*$-representation of $C^\infty(\T^n_\theta)$ on $L_2(\T^n_\theta;\nu(g))$. For curved NC tori we then have the following version of Connes' integration formula. 

\begin{corollary}[Curved integration formula]\label{cor:trace.curved-integration}
 Let $a\in C^\infty(\T^n_\theta)$. Then $a^\circ\Delta_g^{-\frac{n}{2}}$ is spectrally measurable on $L_2(\T^n_\theta;\nu(g))$, and we have
\begin{equation}\label{eq:trace.curved-integration}
 \bint a^\circ\Delta_g^{-\frac{n}{2}}= c(n)(2\pi)^n\tau \big[a\tilde{\nu}(g)\big]. 
\end{equation}
In particular, for $a=1$ we get
\begin{equation}\label{eq:trace.curved-integration-volume}
 \bint \Delta_g^{-\frac{n}{2}}=c(n)\tVol_g(\T^n_\theta). 
\end{equation}
\end{corollary}
\begin{proof}
 Let $a\in C^\infty(\T^n_\theta)$. The left-multiplication by $a^\circ$ is a zeroth order \psido\ with principal symbol $a^\circ$. Therefore, by Proposition~\ref{cor:trace.curved} the operator $a^\circ\Delta_g^{-\frac{n}{2}}$ is spectrally measurable on $L_2(\T^n_\theta;\nu(g))$, and we have 
 \begin{equation*}
 \bint a^\circ\Delta_g^{-\frac{n}{2}}=  \frac{1}{n}\int_{\bS^{n-1}}\tau \big[a^\circ\nu(g)^{-\frac12}|\xi|^{-n}_g\nu(g)^{\frac12}\big] {d}\xi =  \frac{1}{n}\int_{\bS^{n-1}}\tau \big[a|\xi|^{-n}_g\big] {d}\xi, 
\end{equation*}
where we have used the trace property of $\tau$. As in the proof of Corollary~\ref{cor:Curved.local-Weyl}, we have
\begin{equation*}
 \frac{1}{n}\int_{\bS^{n-1}}|\xi|^{-n}_g{d}\xi=c(n)(2\pi)^n\tilde{\nu}(g).
\end{equation*}
This gives~(\ref{eq:trace.curved-integration}). For $a=1$ we get
\begin{equation*}
 \bint \Delta_g^{-\frac{n}{2}}=c(n)(2\pi)^n\tau\big[\tilde{\nu}(g)\big]=c(n)\tVol_g(\T^n_\theta), 
\end{equation*}
which is~(\ref{eq:trace.curved-integration-volume}). The proof is complete. 
\end{proof}

\begin{remark}
 The formulas~(\ref{eq:trace.curved-integration})--(\ref{eq:trace.curved-integration-volume}) show that, in general, the NC integral recaptures the Weyl density $\tilde{\nu}(g)$ and the spectral volume, not the Riemannian density $\nu(g)$ and the Riemannian volume. If $g$ is self-compatible, then $\tilde{\nu}(g)=\nu(g)$ by Proposition~\ref{prop:Curved.spectral-density}, and so we recover the Riemannian density and the Riemannian volume, as on closed manifolds. 
\end{remark}

\begin{remark}
 The curved integration formula~(\ref{eq:trace.curved-integration}) was established in~\cite[Thm.~10.6]{Po:JMP20} together with strong measurability. It was extended in~\cite[Thm.~5.11]{MP:AIM23} to operators of the form $x^\circ\Delta_g^{-\frac{n}{2}}$ with $x\in L_2(\T^n_\theta)$, and of the form $\Delta_g^{-\frac{n}{4}}x^\circ\Delta_g^{-\frac{n}{4}}$ with $x\in L_p(\T^n_\theta)$, $p>1$, where we still set $x^\circ=\nu(g)^{-\frac12}x\nu(g)^{\frac12}$. In both cases strong measurability is established. Corollary~\ref{cor:trace.curved-integration} refines the integration formula of~\cite{Po:JMP20} in the sense that it provides spectral measurability. In the flat case, integration formulas for operators of the form $\Delta^{-\frac{n}{4}}x\Delta^{-\frac{n}{4}}$ with $x$ in $L\!\log\!L(\T^n_\theta)$ are given in~\cite{LZ:arXiv26, Po:SCNCG1} (see also the references therein). We refer to~\cite{Po:curvedQT} for curved versions of these formulas. 
\end{remark}

\subsection{NC integral and quantum ergodicity}\label{subsec:trace.QE}
Combining Proposition~\ref{cor:trace.curved} with the first part of Proposition~\ref{prop:Curved.omega-g} shows that
\begin{equation}\label{eq:trace.omega-g}
 \omega_g(A)= \frac{\bint A\Delta_g^{-\frac{n}{2}}}{\bint \Delta_g^{-\frac{n}{2}}} \qquad \text{for all $A\in \Psi^0(\T^n_\theta)$}. 
\end{equation}
That is, the functional $\omega_g$ against which quantum ergodicity is tested in Section~\ref{subsec:Curved.QE} is the normalized NC integral. In fact, we have the following direct relationship between the NC integral and the Ces\`aro means of Theorem~\ref{thm:Curved.microlocal-Weyl-2}. Its proof does not involve the noncommutative residue. 

\begin{proposition}\label{prop:trace.Cesaro}
 Let $(e_\ell)_{\ell\geq 0}$ be as in Section~\ref{subsec:trace.curved}, and let $A$ be a bounded operator on $L_2(\T^n_\theta;\nu(g))$. Assume that the limit 
 \begin{equation*}
 L:=\lim_{N\rightarrow \infty} \frac{1}{N} \sum_{\ell<N} \acoup{Ae_\ell}{e_\ell}_{\nu(g)} \quad \text{exists}. 
\end{equation*}
Then $A\Delta_g^{-\frac{n}{2}}$ is measurable, and we have
 \begin{equation}\label{eq:trace.Cesaro}
 \bint A\Delta_g^{-\frac{n}{2}} = L \bint \Delta_g^{-\frac{n}{2}}= c(n)\tVol_g(\T^n_\theta)L. 
\end{equation}
\end{proposition}
\begin{proof}
Set $a_\ell=\acoup{Ae_\ell}{e_\ell}_{\nu(g)}$, $\ell \geq 0$, and $\kappa= c(n)\tVol_g(\T^n_\theta)$. The results on modulated operators that we shall use require a positive operator with trivial kernel. We thus replace $\Delta_g^{-\frac{n}{2}}$ by $V:=\Delta_g^{-\frac{n}{2}}+\lambda_1(\Delta_g)^{-\frac{n}{2}}\Pi_0(\Delta_g)$. As $\ker \Delta_g=\C e_0$, we have $Ve_0=\lambda_1(\Delta_g)^{-\frac{n}{2}}e_0$ and $Ve_\ell=\lambda_\ell(\Delta_g)^{-\frac{n}{2}}e_\ell$ for $\ell\geq 1$. As $0<\lambda_1(\Delta_g)\leq \lambda_2(\Delta_g)\leq \cdots$, it follows that $V$ is a positive operator with trivial kernel, and its singular values are 
\begin{equation*}
 \mu_0(V)=\lambda_1(\Delta_g)^{-\frac{n}{2}} \qquad \text{and} \qquad \mu_\ell(V)=\lambda_\ell(\Delta_g)^{-\frac{n}{2}} \quad \text{for $\ell\geq 1$}. 
\end{equation*}
In particular, $Ve_\ell=\mu_\ell(V)e_\ell$ for all $\ell\geq 0$. Moreover, by the Weyl law~(\ref{eq:Curved.Weyl2}) we have $\lambda_\ell(\Delta_g)\sim \kappa^{-\frac{2}{n}}\ell^{\frac{2}{n}}$, and hence 
\begin{equation}\label{eq:trace.Weyl-V}
 \mu_\ell(V)= \kappa \ell^{-1}\left(1+\op{o}(1)\right) \qquad \text{as $\ell \rightarrow \infty$}.
\end{equation}
In particular, $V\in \sL_{1,\infty}$ and $\bint V=\kappa$. In addition, $AV-A\Delta_g^{-\frac{n}{2}}=\lambda_1(\Delta_g)^{-\frac{n}{2}}A\Pi_0(\Delta_g)$ has rank~$\leq 1$. As Dixmier traces vanish on finite-rank operators, it follows that $\bint \Delta_g^{-\frac{n}{2}}=\kappa$, and it is enough to show that $AV$ is measurable and $\bint AV=\kappa L$. 

Recall that an operator $T$ is called $V$-modulated if $\|T(1+tV)^{-1}\|_{\sL_2}=\op{O}(t^{-\frac12})$ as $t\rightarrow \infty$ (see~\cite[Def.~5.1]{KLPS:AIM13}). As $V$ is a positive operator in $\sL_{1,\infty}$, it is $V$-modulated~\cite[Lem.~7.3.4]{LSZ:Book}. As the $V$-modulated operators form a left ideal~\cite[Prop.~5.4]{KLPS:AIM13}, the operator $AV$ is $V$-modulated as well. Therefore, by~\cite[Thm.~5.2]{KLPS:AIM13}, for any eigenvalue sequence $(\lambda_j(AV))_{j\geq 0}$ of $AV$, we have 
\begin{equation*}
 \sum_{j<N} \lambda_j(AV)= \sum_{\ell<N} \acoup{AVe_\ell}{e_\ell}_{\nu(g)} +\op{O}(1) =  \sum_{\ell<N}\mu_\ell(V)a_\ell +\op{O}(1). 
\end{equation*}
As the sequence $(a_\ell)_{\ell \geq 0}$ is bounded,~(\ref{eq:trace.Weyl-V}) gives $\mu_\ell(V)a_\ell=\kappa \ell^{-1}a_\ell+\op{o}(\ell^{-1})$. As $\sum_{1\leq \ell<N}\ell^{-1}=\op{O}(\log N)$, we get
\begin{equation}\label{eq:trace.Cesaro-diagonal}
  \sum_{j<N} \lambda_j(AV)= \kappa \sum_{1\leq \ell<N}\ell^{-1}a_\ell +\op{o}(\log N). 
\end{equation}

Set $S_N=\sum_{\ell<N}a_\ell$, $N\geq 1$. As $a_\ell=S_{\ell+1}-S_\ell$ for all $\ell\geq 1$, a summation by parts gives
\begin{equation*}
 \sum_{1\leq \ell<N}\ell^{-1}a_\ell = \sum_{1\leq \ell<N}\ell^{-1}\left(S_{\ell+1}-S_\ell\right)= \frac{S_N}{N-1}-a_0+ \sum_{2\leq \ell<N} \frac{S_\ell}{\ell(\ell-1)}. 
\end{equation*}
By assumption $S_N=LN+\op{o}(N)$. Thus, $(N-1)^{-1}S_N=\op{O}(1)$ and $\ell^{-1}(\ell-1)^{-1}S_\ell=L\ell^{-1}+\op{o}(\ell^{-1})$ as $\ell \rightarrow \infty$, and hence
\begin{equation*}
 \sum_{1\leq \ell<N}\ell^{-1}a_\ell = L\sum_{2\leq \ell<N}\ell^{-1} +\op{o}(\log N)= L\log N + \op{o}(\log N). 
\end{equation*}
Combining this with~(\ref{eq:trace.Cesaro-diagonal}) we deduce that 
\begin{equation*}
 \frac{1}{\log N} \sum_{j<N} \lambda_j(AV)\longrightarrow \kappa L \qquad \text{as $N\rightarrow \infty$}. 
\end{equation*}
That is, the operator $AV$ is measurable and $\bint AV=\kappa L$. The proof is complete.  
\end{proof}

\begin{remark}
 For $A\in \Psi^0(\T^n_\theta)$ the assumption of Proposition~\ref{prop:trace.Cesaro} holds with $L=\omega_g(A)$ by Theorem~\ref{thm:Curved.microlocal-Weyl-2}. Thus, in this case Proposition~\ref{prop:trace.Cesaro} provides a direct proof of the formula~(\ref{eq:trace.omega-g}). However, it only gives measurability, whereas Proposition~\ref{cor:trace.curved} provides spectral measurability. 
\end{remark}

\begin{remark}
 The proof of Proposition~\ref{prop:trace.Cesaro} also shows that, if $A$ is a bounded operator on $L_2(\T^n_\theta;\nu(g))$, then $A\Delta_g^{-\frac{n}{2}}$ is measurable if and only if the sequence $\acoup{Ae_\ell}{e_\ell}_{\nu(g)}$, $\ell \geq 0$, converges in logarithmic mean (see also~\cite[Thm.~7.6]{KLPS:AIM13} and~\cite[Thm.~7.1.5]{LSZ:Book}). As convergence in logarithmic mean does not imply Ces\`aro convergence, the converse of Proposition~\ref{prop:trace.Cesaro} does not hold. 
\end{remark}

\end{document}